\documentclass[11pt,a4paper]{article}
\usepackage[T1]{fontenc}
\usepackage{lmodern}
\usepackage{amsmath}
\usepackage{amssymb}
\usepackage{amsthm}
\usepackage{enumerate}
\usepackage{microtype}
\usepackage{tikz}
\usepackage{float}
\usepackage[font=small,labelfont=bf,labelsep=period,skip=5pt]{caption}
\usepackage[hmargin=22mm,vmargin=19mm]{geometry}
\usepackage[hidelinks,pdfusetitle]{hyperref}

\newtheorem{theorem}{Theorem}
\newtheorem{proposition}{Proposition}
\newtheorem{lemma}{Lemma}
\newtheorem{corollary}{Corollary}
\theoremstyle{definition}
\newtheorem{definition}{Definition}
\newtheorem{example}{Example}
\theoremstyle{plain}
\newcommand{\pair}[2]{\langle #1,#2\rangle}

\newcommand{\R}{\mathbb{R}}
\newcommand{\C}{\mathbb{C}}
\newcommand{\Ld}{L_\diamond}
\newcommand{\Hd}{H_\diamond}
\newcommand{\dx}[1][x]{\ensuremath{\,{\rm{d}} #1}}
\newcommand{\norm}[1]{\lVert #1\rVert}
\newcommand{\D}{\mathbb{D}}
\newcommand{\HH}{\mathbb{H}}
\newcommand{\db}{\bar\partial}
\DeclareMathOperator{\supp}{supp}

\definecolor{GoetheBlue}{HTML}{004A6F}
\definecolor{GoetheRed}{HTML}{960324}
\definecolor{GoetheLightBlue}{HTML}{E3F1FB}

\allowdisplaybreaks[1]
\title{The planar Calder\'on problem with local boundary measurements}
\author{Bastian Harrach\\[.4em]
  \small Institute of Mathematics, Goethe University Frankfurt, Frankfurt am Main, Germany\\
  \small\href{mailto:harrach@math.uni-frankfurt.de}{\texttt{harrach@math.uni-frankfurt.de}}}
\date{}
\hypersetup{pdfauthor={Bastian Harrach}}

\begin{document}
\maketitle

\begin{abstract}
We consider the two-dimensional Calder\'on problem on bounded domains
for uniformly positive, essentially bounded scalar conductivities.
For simply connected Lipschitz domains, we give a constructive method for recovering
the full Dirichlet-to-Neumann (or Neumann-to-Dirichlet) map from
the corresponding local map on any nonempty relatively open part
of the boundary. The full-data uniqueness theorem of Astala and
P\"aiv\"arinta then implies that either local map uniquely determines
the conductivity.

Moreover, we extend the uniqueness theorem of Astala and P\"aiv\"arinta
to local measurements on arbitrary bounded planar domains.
Either local map determines the conductivity whenever the relatively
open measurement set contains a compact connected set with at least
two points. As a special case, we obtain a new proof of their
full-data uniqueness theorem.
A counterexample based on a Cantor set shows that positive length
alone does not suffice, even if both local maps are known.

\end{abstract}

\setlength{\abovedisplayskip}{7.5pt plus 2pt minus 3pt}
\setlength{\belowdisplayskip}{7.5pt plus 2pt minus 3pt}
\setlength{\belowdisplayshortskip}{5pt plus 2pt minus 2pt}
\setlength{\intextsep}{8pt plus 2pt minus 2pt}

\section{Introduction and main results}\label{section:introduction}

Let $\Omega\subset\R^2$ be a bounded domain and let
$\emptyset\ne\Sigma\subseteq\partial\Omega$ be relatively open.
We consider the problem of determining the conductivity
$\sigma\in L^\infty_+(\Omega)$ in
\begin{equation}\label{eq:conductivity}
 \nabla\cdot(\sigma\nabla w)=0\qquad\text{in }\Omega
\end{equation}
from current and voltage measurements on $\Sigma$.
Here a domain is a connected open set, and $L^\infty_+(\Omega)$
denotes the essentially bounded real functions with positive
essential infimum. We use real function spaces unless indicated
otherwise.

\subsection{Local measurements on a Lipschitz domain}\label{sec:lipschitz}

We first assume $\Omega$ to be a bounded Lipschitz domain. We write $\nu$ for the
outer unit normal, $\mathrm ds$ for arclength measure and
$w|_{\partial\Omega}\in H^{1/2}(\partial\Omega)$ for the trace of $w\in H^1(\Omega)$.

\paragraph{Dirichlet data.}
For $h\in H^{1/2}(\partial\Omega)$ let $v_\sigma^h\in H^1(\Omega)$
be the unique weak solution of
\[
 \nabla\cdot(\sigma\nabla v_\sigma^h)=0\quad\text{in }\Omega,
 \qquad v_\sigma^h=h\quad\text{on }\partial\Omega .
\]
Equivalently, $v_\sigma^h|_{\partial\Omega}=h$ and
\[
 \int_\Omega \sigma\nabla v_\sigma^h\cdot\nabla w\dx=0
 \qquad\text{for all }w\in H^1_0(\Omega).
\]
We denote by $H^{1/2}_{00}(\Sigma)$ the closure in
$H^{1/2}(\partial\Omega)$ of all $h\in H^{1/2}(\partial\Omega)$
with essential support $\supp h\subseteq\Sigma$.
For $g\in H^{-1/2}(\partial\Omega)$ we define its restriction
$g|_\Sigma\in H^{1/2}_{00}(\Sigma)'$ by
\[
 \pair{g|_\Sigma}{h}_\Sigma=\pair{g}{h}_{\partial\Omega}
 \qquad\text{for all }h\in H^{1/2}_{00}(\Sigma).
\]
The \emph{local Dirichlet-to-Neumann map} (DtN) is given by
\[
 \Lambda_\Sigma^{\mathrm{DtN}}(\sigma)\colon H^{1/2}_{00}(\Sigma)\to H^{1/2}_{00}(\Sigma)',
 \qquad h\mapsto (\sigma\partial_\nu v_\sigma^h)|_\Sigma ,
\]
where the current is understood in the weak sense
\begin{equation}\label{eq:local_dtn}
 \langle \Lambda_\Sigma^{\mathrm{DtN}}(\sigma)h_1,h_2\rangle_\Sigma
 =\int_\Omega \sigma\nabla v_\sigma^{h_1}\cdot\nabla v_\sigma^{h_2}\dx
 \qquad\text{for all }h_1,h_2\in H_{00}^{1/2}(\Sigma).
\end{equation}
By the variational formulation, $v_\sigma^{h_2}$ in
\eqref{eq:local_dtn} can be replaced by any lift of $h_2$, i.e., any
$w\in H^1(\Omega)$ with $w|_{\partial\Omega}=h_2$.
For $\Sigma=\partial\Omega$ we obtain the full DtN map
\[
 \Lambda_{\partial\Omega}^{\mathrm{DtN}}(\sigma)\colon
 H^{1/2}(\partial\Omega)\to H^{-1/2}(\partial\Omega).
\]

\paragraph{Neumann data.}
For $g\in H^{-1/2}(\partial\Omega)$, $\pair{g}{1}_{\partial\Omega}=0$,
let $u_\sigma^g\in H^1(\Omega)$ be the unique weak solution of
\[
 \nabla\cdot(\sigma\nabla u_\sigma^g)=0\quad\text{in }\Omega,
 \qquad \sigma\partial_\nu u_\sigma^g=g\quad\text{on }\partial\Omega,
 \qquad \int_\Sigma u_\sigma^g\dx[s]=0 .
\]
Equivalently, $\int_\Sigma u_\sigma^g\dx[s]=0$ and
\begin{equation}\label{eq:Neumann}
 \int_\Omega\sigma\nabla u_\sigma^g\cdot\nabla w\dx
 =\pair{g}{w|_{\partial\Omega}}_{\partial\Omega}
 \qquad\text{for all }w\in H^1(\Omega).
\end{equation}
The trace theorem, Poincar\'e's inequality and the Lax--Milgram
theorem give well-posedness of both boundary value problems.

Let $H^{1/2}(\Sigma)$ be the space of restrictions to $\Sigma$ of
$H^{1/2}(\partial\Omega)$ functions, with the quotient norm.
The subscript $\diamond$ on $L^2(\Sigma)$ and $H^{1/2}(\Sigma)$
denotes zero mean on $\Sigma$.
We identify currents in $\Ld^2(\Sigma)$ with their zero extensions
to $\partial\Omega$ and denote by $\widetilde H^{-1/2}_\diamond(\Sigma)$
their closure in $H^{-1/2}(\partial\Omega)$.
The \emph{local Neumann-to-Dirichlet map} (NtD) is given by
\[
 \Lambda_\Sigma^{\mathrm{NtD}}(\sigma)\colon\widetilde H^{-1/2}_\diamond(\Sigma)
 \to\Hd^{1/2}(\Sigma),\qquad g\mapsto u_\sigma^g|_\Sigma .
\]
The annihilator of $\Ld^2(\Sigma)$ in $H^{1/2}(\partial\Omega)$
consists precisely of the functions constant on $\Sigma$.
Thus $\widetilde H^{-1/2}_\diamond(\Sigma)$ is the dual of
$H^{1/2}(\Sigma)/\R$, which we identify with $\Hd^{1/2}(\Sigma)$
by subtracting the mean.
For $g\in\widetilde H^{-1/2}_\diamond(\Sigma)$ and
$h\in H^{1/2}(\partial\Omega)$ we therefore have
$\pair{g}{h|_\Sigma}_\Sigma=\pair{g}{h}_{\partial\Omega}$.
Taking $\Sigma=\partial\Omega$ also in the normalization of $u_\sigma^g$
gives the full NtD map
\[
 \Lambda_{\partial\Omega}^{\mathrm{NtD}}(\sigma)\colon
 \Hd^{-1/2}(\partial\Omega)\to\Hd^{1/2}(\partial\Omega),\qquad
 \Hd^{-1/2}(\partial\Omega)=
 \{g\in H^{-1/2}(\partial\Omega):\pair{g}{1}_{\partial\Omega}=0\}.
\]
This is the inverse of $\Lambda_{\partial\Omega}^{\mathrm{DtN}}(\sigma)$ restricted to
$\Hd^{1/2}(\partial\Omega)$.
We use the same notation for the usual map
\[
 \Lambda_\Sigma^{\mathrm{NtD}}(\sigma)\colon\Ld^2(\Sigma)\to\Ld^2(\Sigma),
 \qquad g\mapsto u_\sigma^g|_\Sigma .
\]
For these currents the right hand side of \eqref{eq:Neumann} is
$\int_\Sigma gw\dx[s]$. This restriction determines the entire local
NtD by density, since it gives all pairings with $\Ld^2(\Sigma)$.
Both local maps are symmetric by their variational definitions.

\paragraph{Measurements on the half-disk.}
Let $\D\subset\R^2$ be the open unit disk and let
\[
 \D_+=\{x\in\D:x_2>0\},\qquad S=\{x\in\partial\D:x_2>0\},
 \qquad I=(-1,1)\times\{0\}.
\]
Thus $S$ is the open semicircle and $I$ the open diameter of $\D_+$.

\begin{theorem}[Determination of the full DtN map]\label{thm:main}
For $\sigma\in L^\infty_+(\D_+)$ the local DtN map $\Lambda_S^{\mathrm{DtN}}(\sigma)$
determines the full DtN map $\Lambda_{\partial\D_+}^{\mathrm{DtN}}(\sigma)$.
\end{theorem}

The proof of Theorem~\ref{thm:main} in Sections~\ref{sec:boundary}--\ref{sec:mixed}
is constructive. It uses linear equations and successive limits. We obtain no
stability estimate or convergence rate for the full reconstruction.

On a simply connected Lipschitz domain each local map determines
the corresponding full map. This follows by conformal invariance
and the relation between the local maps for reciprocal conductivities
(Section~\ref{sec:transfer}). Full-data uniqueness due to Astala
and P\"aiv\"arinta \cite[Theorem~1]{astala2006calderon} then yields
the following corollary.

\begin{corollary}\label{cor:simple}
Let $\Omega$ be a bounded simply connected planar Lipschitz domain
and $\Sigma$ any nonempty relatively open subset of $\partial\Omega$.
For $\sigma_1,\sigma_2\in L^\infty_+(\Omega)$ we have
\[
 \begin{aligned}
 \Lambda_\Sigma^{\mathrm{DtN}}(\sigma_1)=\Lambda_\Sigma^{\mathrm{DtN}}(\sigma_2)
 &\quad\Longrightarrow\quad \sigma_1=\sigma_2\quad\text{a.e.\ in }\Omega,\\
 \Lambda_\Sigma^{\mathrm{NtD}}(\sigma_1)=\Lambda_\Sigma^{\mathrm{NtD}}(\sigma_2)
 &\quad\Longrightarrow\quad \sigma_1=\sigma_2\quad\text{a.e.\ in }\Omega .
 \end{aligned}
\]
In the second implication currents in $\Ld^2(\Sigma)$ suffice.
\end{corollary}

\subsection{Local Dirichlet data on an arbitrary domain}\label{sec:quot}

As in \cite[Section~2]{astala2006calderon}, for an arbitrary bounded
domain $\Omega\subset\R^2$ we set
\[
 H^{1/2}(\partial\Omega):=H^1(\Omega)/H^1_0(\Omega),\qquad
 H^{-1/2}(\partial\Omega):=H^{1/2}(\partial\Omega)'.
\]
We equip $H^{1/2}(\partial\Omega)$ with the quotient norm and write
$u|_{\partial\Omega}$ for the class of $u$ modulo $H^1_0(\Omega)$.
Constants are identified with their traces.

For $f\in H^{1/2}(\partial\Omega)$ let $v_\sigma^f$ minimize
$\int_\Omega\sigma|\nabla u|^2\dx$ among all $u\in H^1(\Omega)$
with $u|_{\partial\Omega}=f$. Friedrichs' inequality on $H^1_0(\Omega)$,
obtained by zero extension to a ball, gives existence and uniqueness.
The full DtN map is the bounded symmetric operator
$\Lambda_{\partial\Omega}^{\mathrm{DtN}}(\sigma)\colon H^{1/2}(\partial\Omega)\to H^{-1/2}(\partial\Omega)$ given by
\begin{equation}\label{eq:full_dtn}
 \pair{\Lambda_{\partial\Omega}^{\mathrm{DtN}}(\sigma)f}{w|_{\partial\Omega}}
 =\int_\Omega\sigma\nabla v_\sigma^f\cdot\nabla w\dx
 \qquad(w\in H^1(\Omega)).
\end{equation}
The right hand side is independent of the lift since it vanishes
for $w\in H^1_0(\Omega)$ by minimality.
The kernel of the full DtN map consists of the constants.

For $v\in H^1(\Omega)$ let $\supp v$ denote the closure in
$\overline\Omega$ of its essential support in $\Omega$. Set
\[
 H^{1/2}_{00}(\Sigma):=
 \overline{\{v|_{\partial\Omega}:v\in H^1(\Omega),\
                 \supp v\cap\partial\Omega\subseteq\Sigma\}}^{\,H^{1/2}(\partial\Omega)} .
\]
The local DtN map $\Lambda_\Sigma^{\mathrm{DtN}}(\sigma)\colon
H^{1/2}_{00}(\Sigma)\to H^{1/2}_{00}(\Sigma)'$ is defined by
\[
 \pair{\Lambda_\Sigma^{\mathrm{DtN}}(\sigma)f}{h}
 =\pair{\Lambda_{\partial\Omega}^{\mathrm{DtN}}(\sigma)f}{h}
 \qquad(f,h\in H^{1/2}_{00}(\Sigma)).
\]

On a Lipschitz domain the trace theorem gives the definitions in
Section~\ref{sec:lipschitz}. Indeed, for a trace compactly supported
in $\Sigma$ we may multiply any lift by a smooth cutoff equal to one
near the support of the trace and meeting the boundary only in $\Sigma$.

\begin{theorem}[Local Dirichlet data]\label{th:dir}
Let $\Omega$ be a bounded planar domain and $\Sigma\subseteq\partial\Omega$
relatively open. Assume that $\Sigma$ contains a compact connected
set with at least two points. For $\sigma_1,\sigma_2\in L^\infty_+(\Omega)$,
\[
 \Lambda_\Sigma^{\mathrm{DtN}}(\sigma_1)=\Lambda_\Sigma^{\mathrm{DtN}}(\sigma_2)
 \quad\Longrightarrow\quad \sigma_1=\sigma_2\quad\text{a.e.\ in }\Omega .
\]
\end{theorem}

We call such a compact connected set a \emph{nondegenerate continuum}.
Equivalently, $\Sigma$ meets a connected component of $\partial\Omega$
with more than one point, see Section~\ref{sec:geometry}.

Every nonempty relatively open part of a Lipschitz boundary contains
a nondegenerate continuum. Thus Theorem~\ref{th:dir} extends the first
implication in Corollary~\ref{cor:simple} to all bounded planar Lipschitz domains.

\subsection{Local Neumann data on an arbitrary domain}\label{sec:neumann}

Since the full DtN map is symmetric and annihilates constants, it maps
$H^{1/2}(\partial\Omega)/\R$ into its dual
$\Hd^{-1/2}(\partial\Omega)=\{g\in H^{-1/2}(\partial\Omega):\pair{g}{1}=0\}$.
On an arbitrary bounded domain the gradient need not control the
$L^2(\Omega)$ norm modulo constants. We therefore equip
$H^{1/2}(\partial\Omega)/\R$ with the energy norm
\[
 \norm f_E^2=\pair{\Lambda_{\partial\Omega}^{\mathrm{DtN}}(1)f}{f}
 =\min_{u|_{\partial\Omega}=f}\int_\Omega|\nabla u|^2\dx .
\]
We minimize over $u\in H^1(\Omega)$ using any representative of $f$.
Let $\widehat H^{1/2}_\diamond(\partial\Omega)$ denote the completion
in the energy norm. Since this norm is bounded by the quotient norm,
\[
 \widetilde H^{-1/2}_\diamond(\partial\Omega)
 :=\widehat H^{1/2}_\diamond(\partial\Omega)'
 \subseteq\Hd^{-1/2}(\partial\Omega).
\]
This space of \emph{admissible currents} consists of all
$g\in\Hd^{-1/2}(\partial\Omega)$ for which there exists $C>0$ such that
$|\pair{g}{f}|\le C\norm f_E$ for all $f\in H^{1/2}(\partial\Omega)/\R$.
For $0<m\le\sigma\le M$ the Dirichlet principle gives
\begin{equation}\label{eq:coercive}
 m\norm f_E^2\le\pair{\Lambda_{\partial\Omega}^{\mathrm{DtN}}(\sigma)f}{f}\le M\norm f_E^2 .
\end{equation}
Hence the full DtN extends to an isomorphism from the completion
onto its dual. Its inverse is the full NtD map
\[
 \Lambda_{\partial\Omega}^{\mathrm{NtD}}(\sigma)\colon
 \widetilde H^{-1/2}_\diamond(\partial\Omega)
 \to\widehat H^{1/2}_\diamond(\partial\Omega).
\]

\paragraph{Local Neumann data.}
For compact $K\subseteq\partial\Omega$ we say that
$g\in\Hd^{-1/2}(\partial\Omega)$ is supported on $K$ if
$\pair{g}{v|_{\partial\Omega}}=0$ whenever $v\in H^1(\Omega)$ vanishes
near $K$, or equivalently, if $g$ annihilates the traces of
\[
 V_K=\overline{\{v\in H^1(\Omega):\supp v\cap K=\emptyset\}}^{\,H^1(\Omega)} .
\]
For any $\Sigma\subseteq\partial\Omega$ let
$\widetilde H^{-1/2}_\diamond(\Sigma)$ be the closure in
$\widetilde H^{-1/2}_\diamond(\partial\Omega)$ of the admissible currents
supported on compact subsets of $\Sigma$. For compact $K$,
$\widetilde H^{-1/2}_\diamond(K)$ consists precisely of the admissible
currents supported on $K$, since the annihilator of the traces of $V_K$
is closed. Moreover, $V_{\partial\Omega}=H^1_0(\Omega)$, so every
admissible current is supported on $\partial\Omega$.

We measure voltages modulo constants by pairing with local currents.
For relatively open $\Sigma$ the local NtD map
$\Lambda_\Sigma^{\mathrm{NtD}}(\sigma)\colon
 \widetilde H^{-1/2}_\diamond(\Sigma)\to
 \widetilde H^{-1/2}_\diamond(\Sigma)'$ is defined by
\[
 \pair{q}{\Lambda_\Sigma^{\mathrm{NtD}}(\sigma)g}
 =\pair{q}{\Lambda_{\partial\Omega}^{\mathrm{NtD}}(\sigma)g}
 \qquad(g,q\in\widetilde H^{-1/2}_\diamond(\Sigma)).
\]
For $\Sigma=\partial\Omega$ this gives the full NtD by reflexivity.
By polarization the power $\pair{g}{\Lambda_\Sigma^{\mathrm{NtD}}(\sigma)g}$
for all $g\in\widetilde H^{-1/2}_\diamond(\Sigma)$ determines this symmetric map.

\begin{theorem}[Local Neumann data]\label{th:neu}
Let $\Omega$ be a bounded planar domain and $\Sigma\subseteq\partial\Omega$
relatively open and containing a nondegenerate continuum.
For $\sigma_1,\sigma_2\in L^\infty_+(\Omega)$,
\[
 \Lambda_\Sigma^{\mathrm{NtD}}(\sigma_1)=\Lambda_\Sigma^{\mathrm{NtD}}(\sigma_2)
 \quad\Longrightarrow\quad \sigma_1=\sigma_2\quad\text{a.e.\ in }\Omega .
\]
\end{theorem}

\paragraph{Agreement with the usual NtD.}
On a Lipschitz domain the energy and quotient norms are equivalent by
Poincar\'e's inequality. To see that the closed current spaces defined
here and in Section~\ref{sec:lipschitz} coincide, it suffices to compare
their annihilators in $H^{1/2}(\partial\Omega)$.

Let $u\in H^1(\Omega)$. If $u|_{\partial\Omega}$ annihilates
$\widetilde H^{-1/2}_\diamond(\Sigma)$, then $u|_\Sigma$ is constant.
Indeed, on each set of an increasing compact exhaustion of $\Sigma$
we may test with all mean-free $L^2$ currents.
Conversely, let $u|_\Sigma=c$ and let
$K\subseteq\Sigma$ be compact. Choose a smooth cutoff $\chi$ equal to
one near $K$ with support meeting the boundary only in $\Sigma$.
Then $\chi(u-c)\in H^1_0(\Omega)$ and $(1-\chi)(u-c)$ vanishes near
$K$. Hence $u-c\in V_K$ and every $g\in\widetilde H^{-1/2}_\diamond(K)$
annihilates $u|_{\partial\Omega}$. Thus both annihilators consist of
the traces constant on $\Sigma$. Representing voltages by their
mean-free restrictions to $\Sigma$ gives the NtD map of
Section~\ref{sec:lipschitz}.

Thus Theorem~\ref{th:neu} extends the second implication in
Corollary~\ref{cor:simple} to all bounded planar Lipschitz domains.
By density, currents in $\Ld^2(\Sigma)$ suffice.

Either full map determines $\sigma$ on every bounded planar domain.
Indeed, by the reduction in Section~\ref{sec:related} it suffices to
apply Theorem~\ref{th:dir} on a disk.

The assumption in Theorems~\ref{th:dir} and~\ref{th:neu} that $\Sigma$
contains a nondegenerate continuum cannot be replaced by positive
one-dimensional Hausdorff measure. In Appendix~\ref{sec:cantor} we give
an example in which two conductivities differ almost everywhere but
have the same local DtN and NtD maps.

\subsection{Related work}\label{sec:related}

\paragraph{Full and local measurements.}
Calder\'on \cite{Calderon1980} asked whether the full boundary energy
determines the conductivity. Astala and P\"aiv\"arinta
\cite[Theorem~1]{astala2006calderon} proved uniqueness for
$\sigma\in L^\infty_+(\Omega)$ on bounded simply connected planar
domains without boundary regularity assumptions.
Their reduction to the disk \cite[Section~2]{astala2006calderon}
also yields full-data uniqueness on any bounded planar domain.
Indeed, choose a disk $B$ containing $\overline\Omega$ and extend
$\sigma$ by one on $B\setminus\Omega$. For each $w\in H^1(B)$,
minimizing the energy of $w+v$ over $v\in H^1_0(\Omega)$ extended
by zero gives
\[
 \int_{B\setminus\Omega}|\nabla w|^2\dx
 +\pair{\Lambda_{\partial\Omega}^{\mathrm{DtN}}(\sigma)f}{f},
 \qquad f=(w|_\Omega)|_{\partial\Omega}.
\]
Minimizing over $w$ with fixed trace on $\partial B$ and polarizing
yields the full DtN on $B$. For full Neumann data we first invert the
NtD as in Section~\ref{sec:neumann}. Our proofs of
Theorems~\ref{thm:main}--\ref{th:neu} do not use full-data uniqueness.

For degenerate isotropic conductivities on smooth simply connected
planar domains, Astala, Lassas and P\"aiv\"arinta
\cite[Theorem~1.9]{astala2016borderlines} proved full-data uniqueness
under a double exponential integrability condition on the conductivity
and its reciprocal. For a nonuniqueness example involving an anisotropic
conductivity see \cite[Theorem~1.7]{astala2016borderlines}.

On a bounded smooth domain $\Omega\subset\R^n$, $n\ge3$, OpenAI
\cite[Corollary~1.3]{openai2026smooth} proved that the local DtN map on
any nonempty relatively open subset of $\partial\Omega$ determines
every strictly positive $\sigma\in C^\infty(\overline\Omega)$.
For $\sigma\in L^\infty_+(\Omega)$, full-data uniqueness fails even on
a ball. See OpenAI
\cite[Theorem~1.1]{openai2026nonuniqueness} for $n=3$ and Chen, Jiang,
Liu and Tao \cite[Theorem~1.2]{chen2026revisiting} for all $n\ge3$.

Astala, P\"aiv\"arinta and Lassas \cite[Theorem~2.3]{astala2005calderon}
proved uniqueness for isotropic conductivities on simply connected domains
from both local maps. We use their reflection across the diameter in
Section~\ref{sec:half}. On the reflected disk the local DtN gives the
Cauchy data of odd solutions and the local NtD those of even solutions,
up to an additive constant in the voltage. Theorem~\ref{thm:main}
recovers the full DtN on the original half-disk from the local DtN alone.
Tzou \cite{tzou2017reflection} used reflection on the double
of a bordered Riemann surface for the magnetic Schr\"odinger equation.

As observed by Kenig and Salo \cite[Section~1]{kenig2014recent},
local uniqueness for piecewise analytic conductivities follows from
the work of Kohn and Vogelius \cite{kohn1984determining,kohn1985determining}.
For a proof using localized potentials and the local NtD map, see
Harrach \cite[Theorem~3.2 and the subsequent remark]{gebauer2008localized}.
On smooth domains, Krupchyk and Uhlmann
\cite[Theorem~1.1 and Remark~1.2]{krupchyk2020partial} proved injectivity
of the local DtN map linearized at a constant conductivity.

On smooth, possibly multiply connected planar domains, Imanuvilov,
Uhlmann and Yamamoto proved local DtN uniqueness for $C^{4+\alpha}$
conductivities, $\alpha>0$ \cite[Corollary~1.1]{imanuvilov2010calderon}.
They also discussed local NtD uniqueness for $W^{3,p}$ conductivities,
$p>2$, known on the measured part of the boundary
\cite[after Corollary~2]{imanuvilov2015neumann}.

For the Schr\"odinger equation on smooth planar domains, Imanuvilov
and Yamamoto \cite[Theorem~1]{imanuvilov2012inverse} proved uniqueness
from local Cauchy data for $W^{1,p}$ potentials, $p>2$.
C\^arstea, Feizmohammadi, Krupchyk and Uhlmann
\cite[Corollary~1.6]{carstea2026anisotropic} proved that local Cauchy
data determine an $L^\infty$ electric potential in dimensions $n\ge2$
for a fixed smooth Riemannian metric and a fixed smooth magnetic
potential. For the Euclidean metric and zero magnetic potential this
answers Question~1 of Kenig and Salo \cite[Section~8]{kenig2014recent}
on smooth domains.
For merely bounded conductivities the Liouville transformation need
not yield a bounded potential.

For reductions to full data with known conductivity near the boundary
see \cite[Section~1]{kenig2014recent}. For $n\ge3$, Alessandrini and Kim
\cite[Theorem~3.1]{alessandrini2012single} proved H\"older stability
for recovering the full DtN on an interior domain from the local DtN
on the outer boundary. They assume a $W^{2,\infty}$ bound and known
conductivity outside a compact subset of the interior domain.
For smooth Riemannian metrics
that agree near a connected boundary component, Daud\'e, Enciso,
Helffer, Kamran and Nicoleau \cite[Theorem~1.1]{daude2026local}
showed that equality of the local DtN maps on a nonempty open
subset of that component implies equality on the entire component.

For $\sigma=1$ near the boundary of a smooth simply connected planar
domain, Hyv\"onen, Piiroinen and Seiskari \cite[Theorem~2.2]{hyvonen2012point}
recovered the full NtD map from the quadratic form of the difference
of the NtD maps for $\sigma$ and $1$ on mean-free distributions supported
at one fixed boundary point. Under the same assumption on $\sigma$,
Seiskari \cite[Corollary~2.6]{seiskari2014point} allowed piecewise
$C^{1,\alpha}$ boundaries of simply connected Lipschitz domains and
possibly disjoint open sets for current inputs and voltage measurements.

Theorem~\ref{th:dir} answers Question~3 of Kenig and Salo
\cite[Section~8]{kenig2014recent} for bounded measurable conductivities
on planar Lipschitz domains. Indeed, voltages compactly supported in
$\Sigma$ are dense in $H^{1/2}_{00}(\Sigma)$. We require no prior
knowledge of $\sigma$ near the boundary.

\paragraph{Stream functions and duality.}
Kohn and Vogelius \cite[(1.11)--(1.14)]{kohn1987relaxation}
recover boundary values of a stream function by integrating the
normal current. We use this relation in Lemma~\ref{lem:duality} and
to match traces on $S$ in Sections~\ref{sec:boundary} and~\ref{sec:mixed}.
On the unit disk, Borcea, Druskin and Guevara Vasquez
\cite[(A.2)]{borcea2008electrical} relate the full DtN for $\sigma$
to the full NtD for $1/\sigma$. Lemma~\ref{lem:duality} extends this
identity to the whole boundary or an open arc with distinct endpoints
on a simply connected Lipschitz domain.
The two maps in \cite[Theorem~2.3]{astala2005calderon} refer to the
same conductivity, whereas \eqref{eq:ntd_to_dtn} relates reciprocal
conductivities. For the two full DtN maps on the disk see
\cite[Proposition~2.3]{astala2006calderon}.

Borcea, Druskin and Mamonov \cite[footnote~3]{borcea2010circular}
point out the use of convex duality for an insulated boundary.
Section~\ref{sec:energy} gives the corresponding energy identity for
arbitrary bounded domains.

\paragraph{Global solutions.}
Astala and P\"aiv\"arinta \cite[Theorem~4.2 and Proposition~6.1]{astala2006calderon}
constructed solutions of the Beltrami equation with prescribed exponential
behavior at infinity and determined their exterior values from the full DtN map.
For the exterior boundary value problem see also Astala, P\"aiv\"arinta
and Lassas \cite[(45)--(47) and Lemma~3.5(ii)]{astala2005calderon}.

In Section~\ref{sec:half} we construct global solutions of polynomial
growth whose exterior values are determined by the local DtN map on
the semicircle. For $\sigma=1$ this construction yields the Bernstein
basis of each degree on $[-2,2]$ after normalization. For general $\sigma$
we recover their values on the diameter as limits of ratios of expansion
coefficients. An expansion at $-2$ then yields DtN pairings for voltages
supported on disjoint closed subintervals of the diameter.

In Section~\ref{sec:uniqueness} we construct global solutions with
complex geometrical optics (CGO) asymptotics.
Nachman \cite[(0.12) and Theorem~4.1]{nachman1996global}
used a $\bar\partial$-equation in the complex parameter $k$ to recover
solutions from scattering data. In the formulation of Astala and
P\"aiv\"arinta \cite[Corollary~6.2 and (8.2)]{astala2006calderon},
the coefficient of this equation is independent of the spatial variable
and determined by the full DtN map. Our comparison in the parameter
plane in Section~\ref{sec:interior} follows \cite[Sections~5 and~8]{astala2006calderon}.

In Lemmas~\ref{lem:winding}, \ref{lem:upper_values} and~\ref{lem:cgo} we test the conductivity
equation with functions of $u$ and $v$ to relate the zeros of $F=u+iv$
to its winding number. In Section~\ref{sec:area} we use the same idea
to prove Stokes' formula for a continuous logarithm in the presence of
holes. Lemma~\ref{lem:log_derivatives} yields holomorphy of the limits
in Lemmas~\ref{lemma:estimate} and~\ref{lem:limits}. The remark after
Lemma~\ref{lem:limits} gives an alternative proof of the growth estimate
of Astala and P\"aiv\"arinta \cite[Theorem~7.2]{astala2006calderon}.

\section{Preliminaries}\label{sec:basic}

\subsection{Tools from complex analysis}\label{sec:complex}

We identify $\R^2$ with $\C$ and write $z=\xi+i\eta$ for the spatial
variable. In area integrals $\dx[z]$ denotes planar Lebesgue measure.
On an open set we call a function defined up to sets of measure zero
continuous (or holomorphic) if it has a continuous (or holomorphic)
representative. We then identify the function with this representative.

For an open set $\Omega\subseteq\C$ and $F=u+iv\in H^1_{\rm loc}(\Omega;\C)$ we write
\[
 DF=\begin{pmatrix}
 \partial_\xi u&\partial_\eta u\\
 \partial_\xi v&\partial_\eta v
 \end{pmatrix},\qquad
 |DF|^2=|\nabla u|^2+|\nabla v|^2,\qquad
 \partial=\tfrac12(\partial_\xi-i\partial_\eta),\qquad
 \db=\tfrac12(\partial_\xi+i\partial_\eta).
\]
Here $DF=D(u,v)$ is the weak Jacobian matrix of the real map $(u,v)$.
We write $B_r(z_0)$ for the open disk of radius $r>0$ centered at $z_0$,
or $B_r$ when the center is clear. We write $B\Subset\Omega$ for a disk
$B$ with $\overline B\subset\Omega$.

\paragraph{Tangential derivatives.}
Let $J(\xi,\eta)=(-\eta,\xi)$ denote rotation by $\pi/2$.
On a bounded Lipschitz domain $\Omega\subset\C$ let $\tau=J\nu$ be
the positively oriented unit tangent. The tangential derivative
$\partial_\tau\colon H^{1/2}(\partial\Omega)\to H^{-1/2}(\partial\Omega)$
is characterized by
\begin{equation}\label{eq:tangent}
 \pair{\partial_\tau(v|_{\partial\Omega})}{\varphi|_{\partial\Omega}}_{\partial\Omega}
 =-\int_\Omega J\nabla v\cdot\nabla\varphi\dx
 \qquad(v,\varphi\in H^1(\Omega)).
\end{equation}
Indeed, the integral vanishes for $\varphi\in H^1_0(\Omega)$ since
$\nabla\cdot(J\nabla v)=0$, and for $v\in H^1_0(\Omega)$ by skew-symmetry.
Thus the right hand side defines a bounded bilinear form on the
traces by the trace theorem. For $v\in C^\infty(\R^2)$, integration by parts
gives $\partial_\tau v=-J\nabla v\cdot\nu=\nabla v\cdot\tau$ on
$\partial\Omega$. By density, $\partial_\tau$ is the distributional
derivative in oriented arclength on each boundary component.
On $\partial\D$ the orientation is counterclockwise, so
$\partial_\tau=\partial_\theta$ in the angular coordinate $\theta$.
We omit the trace symbol in boundary pairings and denote the transpose
with respect to these pairings by $^*$.

\paragraph{Stream functions.}
Following Kohn and Vogelius \cite[(1.11) and (1.14)]{kohn1987relaxation},
we introduce stream functions. We adopt the sign convention of
Alessandrini and Magnanini \cite[(2.2)]{alessandrini1994elliptic} and
Alessandrini and Isakov \cite[proof of Lemma~2.3]{alessandrini1996analyticity}.
For the relation to the Beltrami equation and the normal current,
see \cite[(2.2$^\prime$)]{alessandrini1994elliptic} and Astala and
P\"aiv\"arinta \cite[Lemma~2.1 and (2.11)]{astala2006calderon}.

\begin{definition}\label{def:stream}
Let $\Omega\subseteq\C$ be open and let $\sigma\colon\Omega\to(0,\infty)$
be measurable. For $u,v\in H^1_{\rm loc}(\Omega)$ we call $v$ a
\emph{stream function} of $u$ for $\sigma$ if
\[
 \nabla v=\sigma J\nabla u\qquad\text{a.e.\ in }\Omega .
\]
\end{definition}

\begin{lemma}[Stream functions]\label{lem:stream}
Let $\Omega\subset\C$ be a bounded simply connected Lipschitz domain
and let $\sigma\in L^\infty_+(\Omega)$. A function $u\in H^1(\Omega)$ solves
$\nabla\cdot(\sigma\nabla u)=0$ weakly in $\Omega$ if and only if
it has a stream function in $H^1(\Omega)$. This function is
unique up to an additive constant.
\end{lemma}

\begin{proof}
We first show that every curl-free field $G\in L^2(\Omega;\R^2)$,
i.e., one satisfying $\partial_\xi G_2=\partial_\eta G_1$ in
distributions, is a gradient.
By Poincar\'e's inequality, $\nabla H^1(\Omega)$ is closed in $L^2(\Omega;\R^2)$.
Orthogonal projection gives
\[
 G=\nabla v+R,\qquad v\in H^1(\Omega),\qquad R\perp\nabla H^1(\Omega).
\]
Then $R$ is divergence-free by orthogonality and curl-free since $G$ is.
Thus $\Delta R=0$ in distributions and $R$ is smooth by Weyl's lemma.
Since $\Omega$ is simply connected, $R=\nabla w$ for some $w\in C^\infty(\Omega)$.
As $\arctan w$ is bounded and $\nabla w\in L^2(\Omega;\R^2)$,
we have $\arctan w\in H^1(\Omega)$. Hence
\[
 0=\int_\Omega R\cdot\nabla(\arctan w)\dx
  =\int_\Omega\frac{|R|^2}{1+w^2}\dx .
\]
Thus $G=\nabla v$.

If $u$ solves the conductivity equation, then $G=\sigma J\nabla u$
is curl-free, so $u$ has a stream function.
Conversely, $\sigma\nabla u=-J\nabla v$ implies
$\nabla\cdot(\sigma\nabla u)=0$ in distributions.
Two stream functions differ by a constant since their gradients agree.
\end{proof}

\begin{lemma}[The Beltrami equation]\label{lem:basic}
Let $\Omega\subseteq\C$ be open, $\sigma\in L^\infty_+(\Omega)$ and
$F=u+iv\in H^1_{\rm loc}(\Omega;\C)$. Then $F$ solves the Beltrami equation
\[
 \db F=\frac{1-\sigma}{1+\sigma}\,\overline{\partial F}
 \qquad\text{a.e.\ in }\Omega
\]
if and only if $v$ is a stream function of $u$ for $\sigma$.
In this case the following assertions hold.
\begin{enumerate}[(i)]
\item We have $\nabla\cdot(\sigma\nabla u)=\nabla\cdot(\sigma^{-1}\nabla v)=0$
in the sense of distributions in $\Omega$ and, almost everywhere in $\Omega$,
\begin{equation}\label{eq:jacobian}
 \nabla u\cdot\nabla v=0,\qquad
 \det DF=\sigma|\nabla u|^2=\sigma^{-1}|\nabla v|^2,\qquad
 |DF|^2=(\sigma+\sigma^{-1})\det DF .
\end{equation}
\item If $\Omega$ is a bounded Lipschitz domain and $F\in H^1(\Omega;\C)$,
then the boundary currents satisfy
\begin{equation}\label{eq:current}
 \sigma\partial_\nu u=\partial_\tau v,\qquad
 \sigma^{-1}\partial_\nu v=-\partial_\tau u
 \qquad\text{in }H^{-1/2}(\partial\Omega).
\end{equation}
\item $F$ is holomorphic on every open subset of $\Omega$ on which
$\sigma=1$ a.e.
\item $F$ is continuous in $\Omega$. There exists $C>0$, independent
of $\Omega$, $\sigma$, $F$ and the disks, such that for all concentric
disks $B_r\subset B_R\Subset\Omega$ with $0<r<R$,
\begin{equation}\label{eq:oscillation}
 \sup_{z,\zeta\in B_r}|F(z)-F(\zeta)|^2
 \le \frac{C}{\log(R/r)}\int_{B_R}|DF|^2\dx[z].
\end{equation}
\item For every $R>0$ there exists $C_R>0$ depending only on $R$
such that for all concentric disks $B_{R/2}\subset B_R\Subset\Omega$,
\begin{equation}\label{eq:local_bound}
 \norm F_{C(\overline{B_{R/2}};\C)}\le C_R\norm F_{H^1(B_R;\C)} .
\end{equation}
\end{enumerate}
Assertions (iv) and (v) hold for every $F\in H^1_{\rm loc}(\Omega;\C)$
with $\det DF>0$ a.e.\ on $\{DF\ne0\}$.
\end{lemma}

\begin{proof}
Multiplying the Beltrami equation by $1+\sigma$ and comparing
real and imaginary parts gives the equivalent system
$\partial_\eta v=\sigma\partial_\xi u$,
$\partial_\xi v=-\sigma\partial_\eta u$, i.e., $\nabla v=\sigma J\nabla u$.

(i) This identity gives \eqref{eq:jacobian}. Taking the divergence of
$\sigma\nabla u=-J\nabla v$ and $\sigma^{-1}\nabla v=J\nabla u$
gives both conductivity equations since $\nabla\cdot(J\nabla w)=0$
in distributions for every $w\in H^1_{\rm loc}(\Omega)$.

(ii) Substituting $-J\nabla v=\sigma\nabla u$ in \eqref{eq:tangent}
gives $\partial_\tau v=\sigma\partial_\nu u$. Applying this to $v$
and its stream function $-u$ gives the second identity in \eqref{eq:current}.

(iii) On any open set where $\sigma=1$ a.e., $\db F=0$ in distributions.
Hence $F$ is holomorphic there by Weyl's lemma.

(iv) By \eqref{eq:jacobian}, $\det DF>0$ a.e.\ on $\{DF\ne0\}$.
Under this condition the theorem of Vodop'janov and Gol'd\v{s}te\u{\i}n,
as stated in \cite[Theorem~1, (1)]{goldstein2019finite}, gives continuity
and \eqref{eq:oscillation}.

(v) Taking $r=R/2$ in \eqref{eq:oscillation} and averaging
$|F(z)|^2\le 2|F(z)-F(\zeta)|^2+2|F(\zeta)|^2$ over
$\zeta\in B_{R/2}$ gives \eqref{eq:local_bound}.
\end{proof}

We next consider the Beltrami equation on the whole plane.
For $r>0$ we write $r\D$ for the open disk of radius $r$ centered at zero.
For a continuous closed curve $\gamma\colon[0,2\pi]\to\C\setminus\{0\}$
we denote by $\operatorname{wind}(\gamma,0)$ the change of a continuous
argument of $\gamma$ divided by $2\pi$. We traverse circles counterclockwise.

Part (a) of the following lemma also follows from the factorization
of Alessandrini and Magnanini \cite[(2.3)]{alessandrini1994elliptic}
and the argument principle, cf.\ Astala and P\"aiv\"arinta
\cite[proof of Proposition~3.3(b)]{astala2006calderon}.
We give a direct variational proof that extends to domains with
holes in Section~\ref{sec:wind}.

\begin{lemma}[Winding numbers and zeros]\label{lem:winding}
Let $\sigma\in L^\infty_+(\R^2)$ with bounded $\supp(\sigma-1)$ and let
$F\in H^1_{\rm loc}(\C;\C)$ satisfy
\begin{equation}\label{eq:beltrami}
 \db F=\frac{1-\sigma}{1+\sigma}\,\overline{\partial F}
 \qquad\text{a.e.\ in }\C .
\end{equation}
Then $F$ is continuous in $\C$ and holomorphic in $\C\setminus\supp(\sigma-1)$.
\begin{enumerate}[(a)]
\item Let $r>0$ with $\supp(\sigma-1)\subset r\D$ and suppose that
$F\ne0$ on $\partial(r\D)$.
The winding number of $\theta\mapsto F(re^{i\theta})$, $0\le\theta\le2\pi$,
about zero is nonnegative. If it vanishes, then $F$ has no zeros in $r\D$.
\item Let $P\colon\C\to\C$ be entire and $c\in\C$. If
\[
 e^{-P(z)}F(z)\longrightarrow c\qquad\text{as }|z|\to\infty,
\]
then $F\equiv0$ for $c=0$ and $F$ has no zeros in $\C$ for $c\ne0$.
In particular, for given $\sigma$, $P$ and $c$ there is at most one
such solution of~\eqref{eq:beltrami}.
\end{enumerate}
\end{lemma}

\begin{proof}
As before, we write $F=u+iv$ with $u,v\in H^1_{\rm loc}(\C)$.
Continuity and holomorphy follow from Lemma~\ref{lem:basic}(iii) and (iv).

\begin{samepage}
(a) Let $r>0$ with $\supp(\sigma-1)\subset r\D$ and suppose that
$F\ne0$ on $\partial(r\D)$.
Set $z(\theta):=re^{i\theta}$ for $0\le\theta\le2\pi$.
Since $F$ is holomorphic near $\partial(r\D)$, the curve $F\circ z$
is of class $C^\infty$. Choose $0<\delta<\min_{\partial(r\D)}|F|$
and a nonnegative $\psi\in C_c^\infty(\C)$ with
\[
 \supp\psi\subset\delta\D,\qquad \psi(0)>0,\qquad
 \int_\C\psi(\zeta)\dx[\zeta]=1.
\]
Define $\Psi\in C^\infty(\R^2)$ by
\[
 \Psi(a,b):=\int_0^a\psi(s+ib)\dx[s]\qquad(a,b\in\R).
\]
\end{samepage}
Then $(\partial_1\Psi)(a,b)=\psi(a+ib)$ for all $a,b\in\R$.
Since $\Psi$ has bounded gradient, the chain rule gives
$\Psi(u,v)\in H^1(r\D)$ and
\[
 \nabla(\Psi(u,v))=\psi(F)\nabla u+(\partial_2\Psi)(u,v)\nabla v
 \qquad\text{a.e.\ in }r\D .
\]
Using \eqref{eq:jacobian}, \eqref{eq:current} and the variational
formulation \eqref{eq:Neumann} for $u$, we obtain
\begin{equation}\label{eq:jacobian_energy}
 \begin{aligned}
 0\le\int_{r\D}\psi(F)\det DF\dx[\zeta]
 &=\int_{r\D}\psi(F)\sigma|\nabla u|^2\dx[\zeta]
 =\int_{r\D}\sigma\nabla u\cdot\nabla(\Psi(u,v))\dx[\zeta]\\
 &=\int_{\partial(r\D)}\Psi(u,v)\,\partial_\tau v\dx[s].
 \end{aligned}
\end{equation}

More generally, let $\delta>0$ and let $\psi\in C_c^\infty(\delta\D)$
be arbitrary. Extend $\psi$ by zero to $\C$ and define $\Psi$ as above.
For every closed piecewise $C^1$ curve
$\gamma=a+ib\colon[0,2\pi]\to\C\setminus\delta\D$ we have
\begin{equation}\label{eq:winding}
 \int_0^{2\pi}\Psi(a(\theta),b(\theta))\,b'(\theta)\dx[\theta]
 =\operatorname{wind}(\gamma,0)\int_\C\psi(\zeta)\dx[\zeta].
\end{equation}
Indeed, let $m=\operatorname{wind}(\gamma,0)$. Interpolate linearly
from $|\gamma(\theta)|$ to $\delta$ and from a continuous argument
of $\gamma(\theta)$ to $m\theta$. This deforms $\gamma$ into
$\theta\mapsto\delta e^{im\theta}$ through closed curves outside
$\delta\D$. Writing $a,b$ for their real and imaginary parts and
$t\in[0,1]$ for the interpolation parameter, integration by parts gives
\[
 \frac{d}{dt}\int_0^{2\pi}\Psi(a,b)\,\partial_\theta b\dx[\theta]
 =\int_0^{2\pi}\psi(a+ib)
   (\partial_t a\,\partial_\theta b-\partial_\theta a\,\partial_t b)\dx[\theta]
 =0.
\]
The endpoint terms cancel since the curves are closed. By Green's
theorem and $(\partial_1\Psi)(\xi,\eta)=\psi(\xi+i\eta)$, one positive
turn around $\partial(\delta\D)$ gives $\int_\C\psi(\zeta)\dx[\zeta]$.
This proves \eqref{eq:winding}.

Applying \eqref{eq:winding} to $\gamma=F\circ z$ and the normalized
$\psi$ in \eqref{eq:jacobian_energy} shows that the boundary integral
equals $\operatorname{wind}(F\circ z,0)$. Hence the winding number
is nonnegative. If it vanishes, \eqref{eq:jacobian_energy} gives
$\nabla u=0$ a.e.\ in
$\{\zeta\in r\D:\psi(F(\zeta))>0\}$. Since $\nabla v=\sigma J\nabla u$,
the same holds for $\nabla v$.
This set is open and contains every zero of $F$ in $r\D$.
Hence $F$ is constant in a neighborhood of each of its zeros,
so its zero set in $r\D$ is both open and closed. Since $r\D$ is
connected and $F\ne0$ on $\partial(r\D)$, this set is empty.

(b) Assume that $F\not\equiv0$. We show that $c\ne0$ and that $F$ has
no zeros in $\C$.

For all sufficiently small $z\ne0$ define
\[
 G(z):=e^{-P(1/z)}F(1/z).
\]
By the removable singularity theorem, $G$ extends holomorphically to a
neighborhood of zero with $G(0)=c$. Moreover, $G$ cannot vanish identically
near zero since otherwise $F$ would vanish near infinity and hence
everywhere by Dirichlet uniqueness for $u$ and $v$.

Thus $G$ has no zeros in a punctured neighborhood of zero. Since $e^{-P}$
has winding number zero on every circle and $z\mapsto1/z$ reverses the
orientation of circles centered at zero, (a) and the argument principle yield
\[
 0\le\operatorname{wind}\big(\theta\mapsto F(re^{i\theta}),0\big)
 =-\operatorname{wind}\big(\theta\mapsto G(r^{-1}e^{i\theta}),0\big)\le0
\]
for all sufficiently large $r>0$. Hence both winding numbers vanish.
By (a), $F$ has no zeros in $\C$, and by the argument principle, $c=G(0)\ne0$.

Applying the case $c=0$ to differences proves uniqueness.
\end{proof}

In Sections~\ref{sec:half} and~\ref{sec:uniqueness} we use the following
lemma to prove that limits of normalized logarithms are holomorphic.
For related weak convergence results for auxiliary Beltrami equations see
\cite[proof of Proposition~7.4]{astala2006calderon} and
\cite[proof of Proposition~4.7, Step~1]{astala2016borderlines}.

\begin{lemma}[Weak convergence of logarithmic derivatives]\label{lem:log_derivatives}
Let $\Omega\subset\C$ be a bounded open set and let $\sigma\in L^\infty_+(\Omega)$.
For each $n\ge1$ let $F_n=u_n+iv_n\in H^1(\Omega;\C)$ satisfy
\[
 \nabla v_n=\sigma J\nabla u_n\quad\text{a.e.\ in }\Omega,\qquad
 F_n(z)\ne0\quad\text{for all }z\in\Omega.
\]
Let $R_n>0$ with $R_n\to\infty$. Then
\[
 \sup_{n\ge1}\left\|\frac{|DF_n|}{R_n|F_n|}\right\|_{L^2(\Omega)}<\infty
 \quad\Longrightarrow\quad
 \frac{\db F_n}{R_nF_n}\rightharpoonup0
 \quad\text{in }L^2(\Omega;\C).
\]
\end{lemma}

\begin{proof}
By Lemma~\ref{lem:basic}, the $F_n$ are continuous and satisfy
$\db F_n=\mu\db\overline{F_n}$ with $\mu:=(1-\sigma)/(1+\sigma)$.
Since $F_n$ has no zeros, the quotient $q_n:=\overline{F_n}/F_n$
satisfies $|q_n|=1$ and the local chain rule gives
$\db q_n=(1-\mu q_n)\db\overline{F_n}/F_n$.
For every integer $m\ge1$ the finite geometric sum yields
\[
 \frac{\db F_n}{R_nF_n}
 =\frac{\mu}{1-\mu q_n}\frac{\db q_n}{R_n}
 =\sum_{j=1}^m\mu^j\db\left(\frac{q_n^j}{jR_n}\right)
   +(\mu q_n)^m\frac{\db F_n}{R_nF_n}.
\]
For each integer $j\ge1$ we have
\[
 \frac{q_n^j}{jR_n}\to0\quad\text{uniformly in }\Omega,\qquad
 \left|\db\left(\frac{q_n^j}{jR_n}\right)\right|
 =\frac{|\db q_n|}{R_n}\le 2\frac{|DF_n|}{R_n|F_n|}.
\]
Thus $\db(q_n^j/(jR_n))$ converges to zero in distributions and,
by the assumed bound, weakly in $L^2(\Omega;\C)$.
Since $\mu^j\in L^\infty(\Omega)$, the sum converges weakly to zero
for every fixed $m$. The $L^2(\Omega)$ norm of the remainder is at most
$C\norm\mu_{L^\infty(\Omega)}^m$ with $C>0$ independent of $m$ and $n$.
Since $\norm\mu_{L^\infty(\Omega)}<1$, the remainder tends to zero
in $L^2(\Omega;\C)$ uniformly in $n$ as $m\to\infty$.
\end{proof}

\subsection{The DtN--NtD identity and measurements with disjoint supports}\label{sec:disjoint}

We extend the DtN--NtD identity of Borcea, Druskin and
Guevara Vasquez \cite[(A.2)]{borcea2008electrical} to local boundary measurements.

\begin{lemma}[A local DtN--NtD identity]\label{lem:duality}
Let $\Omega\subset\C$ be a bounded simply connected Lipschitz domain
and let $\sigma\in L^\infty_+(\Omega)$. Let $\Sigma$ be either
$\partial\Omega$ or an open arc of $\partial\Omega$ with distinct endpoints.
Then the operator
\[
 \partial_\tau|_\Sigma\colon H^{1/2}_{00}(\Sigma)
 \to\widetilde H^{-1/2}_\diamond(\Sigma),\qquad h\mapsto\partial_\tau h,
\]
is surjective. For $\Sigma=\partial\Omega$ its kernel consists of the
constant functions. For a proper arc $\Sigma$ it is an isomorphism.
Moreover,
\begin{equation}\label{eq:ntd_to_dtn}
 \Lambda_\Sigma^{\mathrm{DtN}}(\sigma)
 =(\partial_\tau|_\Sigma)^*
   \Lambda_\Sigma^{\mathrm{NtD}}(1/\sigma)
   (\partial_\tau|_\Sigma).
\end{equation}
In particular, since $\partial_\tau|_\Sigma$ is surjective, the two
boundary maps in \eqref{eq:ntd_to_dtn} determine each other.
\end{lemma}

\begin{proof}
The boundary is a rectifiable Jordan curve with locally bi-Lipschitz
arclength coordinates. For a proper arc $\Sigma$ of length $\ell$ we
identify $H^1_0(\Sigma)$ with $H^1_0(0,\ell)$ in positively oriented
arclength and extend its elements by zero to $\partial\Omega$.
By mollification in arclength these functions are dense in
$H^{1/2}_{00}(\Sigma)$. Their tangential derivatives range over
$\Ld^2(\Sigma)$ since for $g\in\Ld^2(\Sigma)$ the primitive
$h(s)=\int_0^s g(r)\dx[r]$ vanishes at both endpoints.
For $\Sigma=\partial\Omega$ the same argument applies with periodic
$H^1$ functions. Thus by continuity of $\partial_\tau$ and the definition
of $\widetilde H^{-1/2}_\diamond(\Sigma)$, the operator
$\partial_\tau|_\Sigma$ is well defined and has dense range.

Let $h_1,h_2\in H^{1/2}_{00}(\Sigma)$ and set $v=v_\sigma^{h_1}$.
By Lemma~\ref{lem:stream}, $v$ has a stream function $-u$ which we normalize by
$\int_\Sigma u\dx[s]=0$. By \eqref{eq:current},
\[
 \sigma\partial_\nu v=-\partial_\tau u,\qquad
 \sigma^{-1}\partial_\nu u=\partial_\tau h_1 .
\]
Thus $u|_\Sigma=\Lambda_\Sigma^{\mathrm{NtD}}(1/\sigma)\partial_\tau h_1$.
By skew-symmetry in \eqref{eq:tangent},
\[
 \pair{\Lambda_\Sigma^{\mathrm{DtN}}(\sigma)h_1}{h_2}_\Sigma
 =-\pair{\partial_\tau u}{h_2}_{\partial\Omega}
 =\pair{\partial_\tau h_2}{u|_\Sigma}_\Sigma
 =\pair{\partial_\tau h_2}{\Lambda_\Sigma^{\mathrm{NtD}}(1/\sigma)\partial_\tau h_1}_\Sigma .
\]
This proves \eqref{eq:ntd_to_dtn}.

For a proper arc, every $h\in H^{1/2}_{00}(\Sigma)$ vanishes a.e.\ on
the complementary arc of positive length. For $\Sigma=\partial\Omega$
we restrict to $h$ of mean zero. In either case the trace theorem,
Poincar\'e's inequality, \eqref{eq:ntd_to_dtn} and boundedness of the
NtD map yield $c,C>0$ such that for all such $h$,
\[
 \begin{aligned}
 c\norm h_{H^{1/2}(\partial\Omega)}^2
 &\le\pair{\Lambda_\Sigma^{\mathrm{DtN}}(1)h}{h}_\Sigma\\
 &=\pair{\partial_\tau h}{\Lambda_\Sigma^{\mathrm{NtD}}(1)\partial_\tau h}_\Sigma
 \le C\norm{\partial_\tau h}_{H^{-1/2}(\partial\Omega)}^2 .
 \end{aligned}
\]
Since constants have zero derivative, the estimate gives the stated
kernel and a closed range in both cases. Surjectivity follows by density.
\end{proof}

We next show that the local NtD map is determined by measuring voltages
away from the support of each applied current. We use the following
elementary consequence of compactness.

\begin{lemma}[Compact symmetric forms]\label{lem:compact_forms}
Let $H$ be a real Hilbert space and let $b\colon H\times H\to\R$ be a
symmetric bilinear form inducing a compact operator
\[
 B\colon H\to H',\qquad Bu:=b(u,\cdot).
\]
If $v_n\rightharpoonup0$ in $H$, then for every $u\in H$,
\[
 b(u,u)=\lim_{n\to\infty}b(u+v_n,u-v_n).
\]
\end{lemma}

\begin{proof}
By symmetry,
\[
 b(u+v_n,u-v_n)=b(u,u)-b(v_n,v_n).
\]
Since $v_n\rightharpoonup0$ in $H$, the sequence $(v_n)$ is bounded
and $Bv_n\to0$ in $H'$ by compactness. Hence
\[
 |b(v_n,v_n)|\le\norm{Bv_n}_{H'}\norm{v_n}_H\to0.
 \qedhere
\]
\end{proof}

\begin{samepage}
\begin{lemma}[Measurements with disjoint supports]\label{lem:disjoint}
Let $\Omega\subset\R^2$ be a bounded Lipschitz domain,
$\emptyset\ne\Sigma\subseteq\partial\Omega$ relatively open and
$\sigma\in L^\infty_+(\Omega)$.
\begin{enumerate}[(a)]
\item The measurements
$\pair{g_2}{\Lambda_\Sigma^{\mathrm{NtD}}(\sigma)g_1}_\Sigma$
for all $g_1,g_2\in\Ld^2(\Sigma)$ with
$\supp g_1\cap\supp g_2=\emptyset$ and
$\supp g_1\cup\supp g_2\subseteq\Sigma$ determine
\[
 \pair{g_2}{\Lambda_\Sigma^{\mathrm{NtD}}(\sigma)g_1}_\Sigma
 \qquad\text{for all }g_1,g_2\in\Ld^2(\Sigma).
\]
\item For $\sigma_1,\sigma_2\in L^\infty_+(\Omega)$ and
$T:=\Lambda_\Sigma^{\mathrm{NtD}}(\sigma_1)-\Lambda_\Sigma^{\mathrm{NtD}}(\sigma_2)$
on $\Ld^2(\Sigma)$,
\[
 \norm{T}\le 2\sup_{g_1,g_2}
 \frac{|\pair{g_2}{Tg_1}_\Sigma|}
 {\norm{g_1}_{L^2(\Sigma)}\norm{g_2}_{L^2(\Sigma)}} ,
\]
where the supremum is taken over all $g_1,g_2\in\Ld^2(\Sigma)\setminus\{0\}$
with disjoint compact supports in $\Sigma$. The constant $2$ is optimal.
\end{enumerate}
\end{lemma}
\end{samepage}

\begin{proof}
(a) We apply Lemma~\ref{lem:compact_forms} with $H=\Ld^2(\Sigma)$ and
\[
 b(g_1,g_2):=\pair{g_2}{\Lambda_\Sigma^{\mathrm{NtD}}(\sigma)g_1}_\Sigma .
\]
The local NtD is symmetric by \eqref{eq:Neumann} and compact on
$\Ld^2(\Sigma)$ by the compactness of the trace map from $H^1(\Omega)$
to $L^2(\partial\Omega)$.

Let $g\in\Ld^2(\Sigma)$ be a step function in arclength with compact
support in $\Sigma$. Such functions are dense by approximation in
arclength and correction of the integral on a fixed subarc.
Up to endpoints, partition $\{g\ne0\}$ into finitely many arcs on which
$g$ is constant. Divide each arc into $n$ equal intervals.
On each interval put $v_n=g$ on the first half and $v_n=-g$ on the
second, and set $v_n=0$ elsewhere. Then $v_n$ has integral zero on
each interval and $\norm{v_n}_{L^2(\Sigma)}=\norm g_{L^2(\Sigma)}$.
Thus $\int_\Sigma v_n\varphi\dx[s]\to0$ for every
$\varphi\in C(\partial\Omega)$ by uniform continuity.
By density, $v_n\rightharpoonup0$ in $\Ld^2(\Sigma)$. Thus
\[
 \norm{g\pm v_n}_{L^2(\Sigma)}=\sqrt2\,\norm g_{L^2(\Sigma)},\qquad
 b(g,g)=\lim_{n\to\infty}b(g+v_n,g-v_n).
\]

For fixed $n$, shrink every half-interval about its midpoint by the
same factor $\alpha\in(0,1)$, retaining the values of $g\pm v_n$ on the
smaller intervals and setting both currents to zero elsewhere.
The resulting currents still have zero mean, have disjoint compact
supports in $\Sigma$ and converge in $L^2(\Sigma)$ to $g\pm v_n$
as $\alpha\uparrow1$. Thus the measurements determine $b(g,g)$.
Polarization and density now give (a).

(b) Applying the limit formula in (a) to the difference of the two forms bounds
$|\pair{g}{Tg}_\Sigma|$ by $2\norm g_{L^2(\Sigma)}^2$ times the supremum
in (b) for each step function $g$ as above. The estimate follows by
density and self-adjointness.
For $\sigma_1=1$ and $\sigma_2=2$ we have
$T=\Lambda_\Sigma^{\mathrm{NtD}}(1)/2\ge0$. If $g_1,g_2\in\Ld^2(\Sigma)$
have disjoint supports and unit norm, then $\norm{g_1\pm g_2}_{L^2(\Sigma)}^2=2$.
Hence both values $\pair{g_1\pm g_2}{T(g_1\pm g_2)}_\Sigma$ lie in
$[0,2\norm T]$. Their difference is $4\pair{g_2}{Tg_1}_\Sigma$,
which proves optimality.
\end{proof}

\section{From local to full boundary measurements}\label{sec:half}

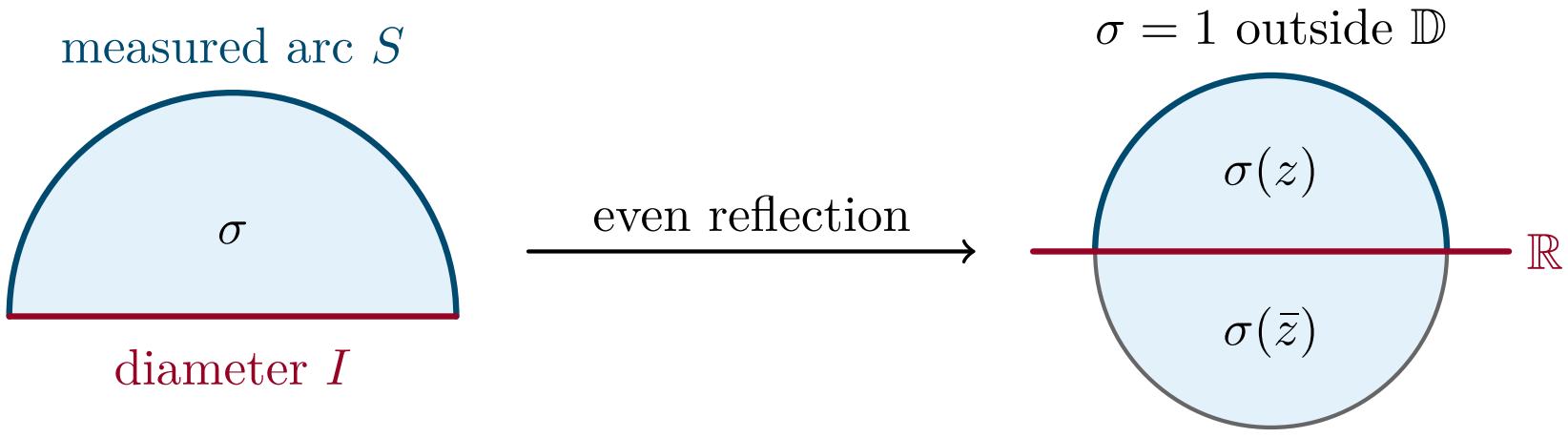
\begin{figure}[H]
\centering
\begin{tikzpicture}[x=1cm,y=1cm,font=\small,line cap=round]
\begin{scope}[xshift=-3.6cm,yshift=-.45cm]
\fill[GoetheLightBlue] (1.55,0) arc(0:180:1.55)--cycle;
\draw[GoetheBlue,very thick] (1.55,0) arc(0:180:1.55);
\draw[GoetheRed,very thick] (-1.55,0)--(1.55,0);
\node at (0,.58) {$\sigma$};
\node[GoetheBlue] at (0,1.88) {measured arc $S$};
\node[GoetheRed] at (0,-.35) {diameter $I$};
\end{scope}
\draw[->,thick] (-1.55,0)--(1.55,0) node[midway,above] {even reflection};
\begin{scope}[xshift=3.6cm]
\fill[GoetheLightBlue] (0,0) circle (1.22);
\draw[GoetheBlue,very thick] (1.22,0) arc(0:180:1.22);
\draw[black!60,thick] (-1.22,0) arc(180:360:1.22);
\draw[GoetheRed,very thick] (-1.65,0)--(1.65,0);
\node at (0,.55) {$\sigma(z)$};
\node at (0,-.56) {$\sigma(\bar z)$};
\node[GoetheRed] at (1.90,0) {$\R$};
\node at (0,1.56) {$\sigma=1$ outside $\D$};
\end{scope}
\end{tikzpicture}
\caption{Extension of the conductivity from $\D_+$ to $\C$.}
\label{fig:reflection}
\end{figure}

Let $\sigma\in L^\infty_+(\D_+)$ and let $S,I$ be as defined before
Theorem~\ref{thm:main}.
Throughout this section, $H^{1/2}_{00}(S)$ and the local DtN map on
$S$ refer to the half-disk $\D_+$.
We identify $I$ with $(-1,1)$ and write $r\D_+$ for the upper half
of $r\D$. On $\partial\D$ we differentiate counterclockwise, also for
traces taken from outside $\D$.
As shown in Figure~\ref{fig:reflection}, we extend $\sigma$ to $\C$
by even reflection across $I$ as in
\cite[proof of Theorem~2.3]{astala2005calderon} and by one outside
$\D$ as in \cite[Section~1]{astala2006calderon}.

For $\sigma=1$ and each integer $N\ge0$ the polynomials
\[
 (2+z)^j(2-z)^k,\qquad j,k=0,1,\ldots,\quad j+k=N,
\]
give the Bernstein basis on $[-2,2]$ after normalization.
For general $\sigma$ we construct solutions of the Beltrami equation
for $1/\sigma$ with the same orders of vanishing at $-2$ and $2$.
By Lemma~\ref{lem:basic}, their imaginary parts solve the conductivity
equation for $\sigma$. In Section~\ref{sec:boundary} we determine the
exterior values of these solutions from the local DtN map on $S$.
In Section~\ref{sec:diameter} we use a recursion in the degree $N$ to
recover their values on $I$. In Section~\ref{sec:mixed} we then
determine the full DtN map.

\subsection{Construction of global solutions}\label{sec:boundary}

We first extend boundary values on $S$ as imaginary parts of
holomorphic functions outside $\overline\D$.

\begin{lemma}[Extension of boundary values]\label{lem:extension}
For $f\in H^{1/2}(\partial\D)$ let $v:=v_1^f$ in $\D$ and let $-u$
be its stream function for conductivity one, normalized by
$\int_{\partial\D}u\dx[s]=0$. We define
\[
 (\mathcal S f)(z):=(-u+iv)(1/\bar z)\qquad (|z|>1).
\]
For $f\in H^{1/2}_{00}(S)$ we define
\[
 \mathcal S_+f:=\mathcal S(f^{\mathrm{odd}}),\qquad
 f^{\mathrm{odd}}(z):=f(z),\quad f^{\mathrm{odd}}(\bar z):=-f(z)
 \qquad\text{for a.e. }z\in S .
\]
For every $r>1$ the operators
\[
 \mathcal S\colon H^{1/2}(\partial\D)\to H^1(r\D\setminus\overline\D;\C),
 \qquad
 \mathcal S_+\colon H^{1/2}_{00}(S)\to H^1(r\D\setminus\overline\D;\C)
\]
are bounded and real-linear and their images consist of holomorphic functions.
\begin{enumerate}[(a)]
\item For $f\in H^{1/2}(\partial\D)$ we have
\[
 (\Im\mathcal S f)|_{\partial\D}=f,\quad
 \partial_\tau\Re\mathcal S f=\Lambda_{\partial\D}^{\mathrm{DtN}}(1)f,\quad
 \lim_{|z|\to\infty}(\mathcal S f)(z)=\frac{i}{2\pi}\int_{\partial\D}f\dx[s].
\]
\item For $f\in H^{1/2}_{00}(S)$ we have
$(\mathcal S_+f)(\bar z)=\overline{(\mathcal S_+f)(z)}$ for $|z|>1$ and
\[
 (\Im\mathcal S_+f)|_S=f,\quad
 (\partial_\tau\Re\mathcal S_+f)|_S=\Lambda_S^{\mathrm{DtN}}(1)f,\quad
 \lim_{|z|\to\infty}\mathcal S_+f(z)=0 .
\]
\end{enumerate}
\end{lemma}

\begin{proof}
(a) Since $\nabla v=J\nabla u$, $u+iv$ is holomorphic in $\D$ and
$(\mathcal S f)(z)=-\overline{(u+iv)(1/\bar z)}$ is holomorphic for
$|z|>1$. By \eqref{eq:current} and the normalization,
$u=u_1^{\partial_\tau f}$. Thus boundedness and real linearity follow
from those of the solution operators and inversion. On $\partial\D$
the trace is $-u+if$ and $-\partial_\tau u=\partial_\nu v$ by
\eqref{eq:current}. The limit follows from the mean value property at zero.

(b) Let $f\in H^{1/2}_{00}(S)$. Odd reflection of the harmonic function
on $\D_+$ with trace $f$ on $S$ and zero on $I$ gives a harmonic
function $v\in H^1(\D)$ with trace $f^{\mathrm{odd}}$. Thus the trace
theorem gives boundedness of $f\mapsto f^{\mathrm{odd}}$ into
$H^{1/2}(\partial\D)$. Apply (a) to $f^{\mathrm{odd}}$. Since $v$ is
odd, the corresponding $u$ is even. This gives the symmetry of
$\mathcal S_+f$, and the limit at infinity is zero by oddness of
$f^{\mathrm{odd}}$. On $S$ the trace is $-u+if$. Applying
\eqref{eq:current} on $\D_+$ gives
$-(\partial_\tau u)|_S=\Lambda_S^{\mathrm{DtN}}(1)f$.
\end{proof}

\begin{definition}[Global solutions of polynomial growth]\label{def:global}
We call $F\in H^1_{\rm loc}(\C;\C)$ a \emph{global solution of
polynomial growth} if
\begin{equation}\label{eq:exterior_system}
 \db F=\frac{\sigma-1}{\sigma+1}\,\overline{\partial F}
 \qquad\text{a.e.\ in }\C
\end{equation}
and there exist $C>0$ and an integer $N\ge0$ such that
\[
 |F(z)|\le C(1+|z|)^N\qquad\text{for all }z\in\C .
\]
Since $F$ is holomorphic for $|z|>1$, its Laurent expansion at infinity
yields a unique polynomial $P_F\in\C[z]$ such that
\[
 F(z)-P_F(z)\longrightarrow0\qquad (|z|\to\infty).
\]
We call $P_F$ the \emph{polynomial part} of $F$. We call $F$
\emph{symmetric} if
\[
 F(\bar z)=\overline{F(z)}\qquad\text{for all }z\in\C .
\]
\end{definition}

Throughout this section we refer to global solutions of polynomial
growth simply as global solutions.
For the relation between growth and zeros see also
\cite[Proposition~3.3 and the subsequent discussion]{astala2006calderon}.

\begin{lemma}[Global solutions]\label{lemma:boundary}
\begin{enumerate}[(a)]
\item For every polynomial $P\in\R[z]$ there exists a unique global
solution $F$ with $P_F=P$. The solution is symmetric
and depends real-linearly on $P$. Given $P$, the local DtN map
$\Lambda_S^{\mathrm{DtN}}(\sigma)$ determines $F(z)$ for all $|z|>1$.
\item Every nonzero global solution $F$ has $P_F\ne0$ and at most $\deg P_F$
zeros in $|z|>1$, counted with multiplicity. If equality holds,
$F$ has no zeros in $\overline\D$.
\item For $j,k=0,1,\ldots$ there is a unique global solution $F_{j,k}$ with
orders of vanishing at least $j$ at $-2$ and $k$ at $2$ such that
\[
 \lim_{|z|\to\infty}\frac{F_{j,k}(z)}{z^{j+k}}=(-1)^k .
\]
It is symmetric, has precisely the prescribed zeros with the stated
orders and is positive on $(-2,2)$. We have $F_{0,0}=1$ and
\begin{equation}\label{eq:recursion}
 F_{j+1,k}+F_{j,k+1}=C_{j,k}F_{j,k},\qquad
 C_{j,k}:=\frac{F_{j+1,k}^{(k)}(2)}{F_{j,k}^{(k)}(2)}>0 .
\end{equation}
The local DtN map $\Lambda_S^{\mathrm{DtN}}(\sigma)$ determines
$C_{j,k}$ and $F_{j,k}(z)$ for all $|z|>1$.
\end{enumerate}
\end{lemma}

\begin{proof}
(a) Let $P\in\R[z]$ be a polynomial. The difference of two global
solutions with polynomial part $P$ solves
\eqref{eq:exterior_system} and tends to zero at infinity. Applying
Lemma~\ref{lem:winding}(b) with conductivity $1/\sigma$, the zero
function as exponent and $c=0$ gives uniqueness.

We construct a symmetric solution with $P_F=P$.
Since $P$ is real at $\pm1$, $b:=(\Im P)|_S$ belongs to $H^1_0(S)$.
Solve
\begin{equation}\label{eq:boundary}
 Lf=2\Lambda_S^{\mathrm{DtN}}(1)b,\qquad
 L:=\Lambda_S^{\mathrm{DtN}}(\sigma)+\Lambda_S^{\mathrm{DtN}}(1).
\end{equation}
By the trace theorem and Poincar\'e's inequality for functions with
zero trace on $I$, $L$ is coercive on $H^{1/2}_{00}(S)$.
Thus \eqref{eq:boundary} has a unique solution $f$ in this space.
For $|z|>1$ set
\begin{equation}\label{eq:exterior}
 F(z):=P(z)+\mathcal S_+(f-b)(z).
\end{equation}
By Lemma~\ref{lem:extension}(b), $F$ is symmetric, has polynomial
part $P$ and satisfies $\Im F=f$ on $S$.
Since $\Im P=0$ on $I$, \eqref{eq:current} applied to $P$ gives
\[
 (\partial_\tau\Re F)|_S
 =-\Lambda_S^{\mathrm{DtN}}(1)b+\Lambda_S^{\mathrm{DtN}}(1)(f-b)
 =-\Lambda_S^{\mathrm{DtN}}(\sigma) f .
\]
In $\D_+$ take $v=v_\sigma^f$ and let $-u$ be a stream function of
$v$ for $\sigma$. By \eqref{eq:current}, $u$ and $\Re F$ have the
same tangential derivative on $S$. As $S$ is connected, we choose the
constant in $u$ so that their traces agree. Gluing $u+iv$ to $F$
gives a solution in the upper half-plane with real trace on $\R$.
Even reflection of the real part and odd reflection of the imaginary
part give the desired global solution since $\sigma$ is even.
Real linearity in $P$ follows from uniqueness and the real linearity
of \eqref{eq:exterior_system}. Given $P$, \eqref{eq:boundary} and
\eqref{eq:exterior} determine the exterior values from
$\Lambda_S^{\mathrm{DtN}}(\sigma)$.

(b) Let $F$ be a nonzero global solution. By uniqueness in (a) for
$P=0$, we have $P_F\ne0$. Let $d=\deg P_F$. On every sufficiently large circle
the winding number of $F$ about zero is $d$. For $r>1$ with $F\ne0$
on $\partial(r\D)$ the winding number on this smaller circle is
nonnegative by Lemma~\ref{lem:winding}(a). By the argument principle,
the difference counts the zeros in $|z|>r$ with multiplicity.
Since the exterior zeros are isolated, we may let $r$ decrease to
one through such radii.
If there are $d$ exterior zeros, the winding number vanishes for
$r$ sufficiently close to one. The same lemma excludes zeros in $r\D$.

(c) Let $N:=j+k$. By (a), the global solutions with
$P_F\in\operatorname{span}_{\R}\{1,z,\ldots,z^N\}$ form a real
vector space of dimension $N+1$. By symmetry,
\[
 F^{(\ell)}(-2)=0\quad\text{for }0\le\ell<j,\qquad
 F^{(\ell)}(2)=0\quad\text{for }0\le\ell<k
\]
are $N$ homogeneous real linear conditions. Hence there is a nonzero
solution. By (b), its polynomial part has degree $N$, so we may
normalize its leading coefficient to $(-1)^k$.
The difference of two global solutions with the prescribed orders
and normalization has polynomial part zero or of degree less than
$N$. Since it satisfies the same $N$ vanishing conditions, it is
identically zero by (b).

Thus $F_{0,0}=1$. By (b), the prescribed orders are exact and there
are no other zeros. By symmetry and the normalization, $F_{j,k}$ has
sign $(-1)^k$ on $(2,\infty)$. Since its order at $2$ is $k$, it is
positive on $(-2,2)$.

The leading terms of $F_{j+1,k}$ and $F_{j,k+1}$ cancel. Their sum
therefore belongs to the above space and satisfies the same $N$
conditions. By uniqueness it is a multiple of $F_{j,k}$, and the
factor is positive since all three functions are positive on $(-2,2)$.
Taking the $k$th derivative at $2$ gives \eqref{eq:recursion}.

By (a), the local DtN map determines the exterior values and hence
the derivatives at $\pm2$ of the solutions with polynomial parts
$1,z,\ldots,z^N$. In this basis the $N$ equations and the normalization
thus determine the coefficients of $F_{j,k}$ and hence its exterior
values. Now \eqref{eq:recursion} gives $C_{j,k}$.
\end{proof}

The next estimate is the analogue of
\cite[Theorem~7.2]{astala2006calderon} for the solutions $F_{j,k}$.

\begin{lemma}[Growth of the global solutions]\label{lemma:estimate}
For every $\varepsilon>0$ there is an integer $N_0\ge1$ such that
for all $j,k\ge0$ with $N:=j+k\ge N_0$ and all $z\in\C$,
\begin{equation}\label{eq:growth}
 e^{-\varepsilon N}\le
 \left|\frac{F_{j,k}(z)}{(2+z)^j(2-z)^k}\right|
 \le e^{\varepsilon N}.
\end{equation}
At $-2$ and $2$ the quotient is defined by continuity.
\end{lemma}

\begin{proof}
(a) \emph{Energy of the logarithm.}
Write $F=F_{j,k}$. By Lemma~\ref{lemma:boundary}(c) the quotient
in \eqref{eq:growth} is continuous and nonzero on the Riemann sphere
and equals one at infinity. It thus has a continuous logarithm
$W=W_{j,k}$ with $W(\infty)=0$. In $2\D$ put
\[
 M(z):=j\log(2+z)+k\log(2-z)+W(z).
\]
Here and below, $\log\colon\C\setminus(-\infty,0]\to\R+i(-\pi,\pi)$
denotes the principal logarithm. Then $e^M=F$. By the chain rule applied
locally and \eqref{eq:jacobian}, $M\in H^1_{\rm loc}(2\D;\C)$ and
\begin{equation}\label{eq:log_jac}
 \det DM=\frac{\det DF}{|F|^2},\qquad
 |DM|^2=\frac{|DF|^2}{|F|^2}=(\sigma+\sigma^{-1})\det DM .
\end{equation}
For $1<r<2$, \eqref{eq:tangent} gives
\begin{equation}\label{eq:log_energy}
 \int_{r\D}\det DM\dx[z]
 =\frac12\Im\int_0^{2\pi}\overline{M(re^{i\theta})}\,
       \partial_\theta M(re^{i\theta})\dx[\theta]
 \le\int_{r\D}\left|\frac j{2+z}-\frac k{2-z}\right|^2\dx[z] .
\end{equation}
Indeed, a Fourier mode $a_m e^{im\theta}$ contributes $\pi m|a_m|^2$
to the middle expression and the mixed terms vanish. Since $W$ is
holomorphic outside $\overline\D$ and vanishes at infinity, it has
only negative modes. The function $M-W$ is holomorphic in $2\D$
and has only nonnegative modes. Dropping the negative modes thus
gives the integral of $\det D(M-W)=|(M-W)'|^2$.

(b) \emph{Compactness.}
Since $|(M-W)'|\le 2N$ on $(3/2)\D$, \eqref{eq:log_jac} and
\eqref{eq:log_energy} yield
\[
 \norm{DM}_{L^2((3/2)\D)}\le CN
 \qquad\text{for all }j,k\ge0,\quad N=j+k,
\]
with $C>0$ depending only on $\sigma$.
By \eqref{eq:log_jac} we may apply \eqref{eq:oscillation} to $M$.
Thus $M/N$ and hence $W/N$ are equicontinuous on
$\overline{(5/4)\D}$ for $N>0$. Since $W$ has mean zero on the
boundary circle, $W/N$ is uniformly bounded there and in the disk.

Let $R_n:=j_n+k_n>0$ with $R_n\to\infty$. By Arzel\`a--Ascoli on $\overline{(5/4)\D}$
and the exterior maximum principle applied to differences we may
pass to a subsequence such that
\[
 W_n:=\frac{W_{j_n,k_n}}{R_n}\longrightarrow W_*
 \qquad\text{uniformly on }\C .
\]
The limit is holomorphic for $|z|>1$ and vanishes at infinity.

(c) \emph{Holomorphy of the limit.}
On $B:=(5/4)\D$ the solutions $F_n:=F_{j_n,k_n}$ have no zeros
by Lemma~\ref{lemma:boundary}(c). By \eqref{eq:log_jac} and (b),
$|DF_n|/(R_n|F_n|)$ is bounded in $L^2(B)$. Since $M-W$ is
holomorphic on $B$, Lemmas~\ref{lem:basic} and~\ref{lem:log_derivatives}
applied to $1/\sigma$ give
\[
 \db W_n=\frac{\db F_n}{R_nF_n}\rightharpoonup0
 \qquad\text{in }L^2(B;\C).
\]
Thus $\db W_*=0$ in $B$. By Weyl's lemma $W_*$ is entire and hence zero.
Since every sequence with $j_n+k_n\to\infty$ has such a subsequence,
\eqref{eq:growth} follows by exponentiation.
\end{proof}

\subsection{Determination of the values on the diameter}\label{sec:diameter}

For each integer $N\ge0$ the functions $F_{m,N-m}$, $0\le m\le N$,
form a basis of the real space of global solutions with
$P_F\in\operatorname{span}_{\R}\{1,z,\ldots,z^N\}$. Indeed, this space
has dimension $N+1$ and the functions have distinct orders at $-2$
by Lemma~\ref{lemma:boundary}.

Fix an integer $n\ge0$. For $N\ge n$ define $a_{m,N}$ and $d_{m,N}$ by
\begin{equation}\label{eq:basis}
 1=\sum_{m=0}^N a_{m,N} F_{m,N-m},\qquad
 F_{n,0}=\sum_{m=0}^N d_{m,N}\,a_{m,N} F_{m,N-m}.
\end{equation}
Starting with $F_{0,0}=1$ and $F_{n,0}$ at degrees $0$ and $n$,
respectively, we obtain both expansions by repeated use of
\eqref{eq:recursion}. Since $C_{j,k}>0$, all $a_{m,N}$ are positive
and the $d_{m,N}$ are well defined. By Lemma~\ref{lemma:boundary}(c),
the local DtN map determines the $C_{j,k}$ and hence all coefficients
in \eqref{eq:basis}.
For $\sigma=1$ the summands in the first expansion are
$\binom Nm t^m(1-t)^{N-m}$ with $t=(2+z)/4$.

\begin{lemma}[Values on the diameter]\label{lemma:diameter}
Fix an integer $n\ge0$ and let $d_{m,N}$ be as in \eqref{eq:basis}.
Then $F_{n,0}$ is nondecreasing on $[-2,2]$ and
\begin{equation}\label{eq:read}
 F_{n,0}(s)=\lim_{N\to\infty}d_{\lfloor Nt\rfloor,N},
 \qquad t=\frac{2+s}{4},\quad -2\le s\le2,
\end{equation}
with uniform convergence on $[-2,2]$.
\end{lemma}

\begin{proof}
For $N=n$ only $d_{n,n}=1/a_{n,n}$ is nonzero.
By \eqref{eq:recursion}, $a_{m,N+1}$ is the sum of the contributions
from indices $m-1$ and $m$ at degree $N$. In the second expansion
in \eqref{eq:basis} the same contributions are multiplied by
$d_{m-1,N}$ and $d_{m,N}$, respectively. Thus $d_{m,N+1}$ is a
convex combination of these two numbers. At either end the single
coefficient is unchanged. By induction,
\[
 0\le d_{0,N}\le d_{1,N}\le\cdots\le d_{N,N}=d_{n,n}
 \qquad\text{for all }N\ge n .
\]

Fix $s\in(-2,2)$ and put $t=(2+s)/4$. We show that for every
$\delta>0$,
\[
 \lim_{N\to\infty}\sum_{|m/N-t|\ge\delta}a_{m,N}F_{m,N-m}(s)=0 .
\]
For $\alpha=m/N$ set $s_m=4\alpha-2$. All summands in the first
expansion in \eqref{eq:basis} are nonnegative on $[-2,2]$, so
$0<a_{m,N}F_{m,N-m}(s_m)\le1$, including for $m=0,N$.
By \eqref{eq:growth}, for every $\varepsilon>0$, all sufficiently
large $N$ and all $0\le m\le N$,
\[
 a_{m,N}F_{m,N-m}(s)
 \le\frac{F_{m,N-m}(s)}{F_{m,N-m}(s_m)}
 \le\left[e^{2\varepsilon}
 \left(\frac{t}{\alpha}\right)^\alpha
 \left(\frac{1-t}{1-\alpha}\right)^{1-\alpha}\right]^N .
\]
The product of the last two factors extends continuously to
$1-t$ at $\alpha=0$ and $t$ at $\alpha=1$. By the weighted
arithmetic and geometric mean inequality it is strictly less than
one for $\alpha\ne t$. For $|\alpha-t|\ge\delta$ we may therefore
choose $\varepsilon>0$ so small that the bracket is uniformly
bounded by some $q<1$. This proves the claim.

Let $-2<s_-<s<s_+<2$. At $s_-$ the sum over $m>\lfloor Nt\rfloor$
tends to zero, and at $s_+$ the sum over $m<\lfloor Nt\rfloor$
tends to zero. By \eqref{eq:basis} and the monotonicity and
boundedness of the coefficients,
\[
 F_{n,0}(s_-)\le\liminf_{N\to\infty}d_{\lfloor Nt\rfloor,N}
 \le\limsup_{N\to\infty}d_{\lfloor Nt\rfloor,N}\le F_{n,0}(s_+).
\]
Letting $s_\pm\to s$ proves \eqref{eq:read} for $-2<s<2$.
At the endpoints, \eqref{eq:basis} gives $d_{0,N}=F_{n,0}(-2)$ and
$d_{N,N}=F_{n,0}(2)$ for every $N\ge n$ since only one basis function
is nonzero at each endpoint. The approximating functions are nondecreasing in $s$,
and so is their limit. For $\varepsilon>0$ subdivide $[-2,2]$ into
finitely many intervals on each of which $F_{n,0}$ varies by less
than $\varepsilon$. Once the error at the subdivision points is less
than $\varepsilon$, monotonicity bounds it by $2\varepsilon$ everywhere.
\end{proof}

\subsection{Determination of the full DtN map}\label{sec:mixed}

\paragraph{Measurements on different parts of the boundary.}
For $h\in H^{1/2}_{00}(I)$ let $f_h\in H^{1/2}_{00}(S)$ be the unique
solution of
\begin{equation}\label{eq:arc_trace}
 Lf_h=-(\Lambda_{\partial\D_+}^{\mathrm{DtN}}(\sigma)h)|_S,\qquad
 L=\Lambda_S^{\mathrm{DtN}}(\sigma)+\Lambda_S^{\mathrm{DtN}}(1).
\end{equation}
Existence and uniqueness follow from the coercivity of $L$.
We first determine the Fourier sine coefficients of $f_h$ and thus
the current $-Lf_h$ on $S$.

For each integer $n\ge1$ let $F$ be the global solution with
polynomial part $P_F(z)=z^n$ and set $f_n:=(\Im F)|_S\in H^{1/2}_{00}(S)$.
By Lemma~\ref{lemma:boundary}, the polynomial parts of
$F_{0,0},\ldots,F_{n,0}$ are known monic polynomials of degrees
$0,\ldots,n$, respectively. Expanding $z^n$ in this basis gives $F$
as a known real linear combination of $F_{0,0},\ldots,F_{n,0}$.
Thus $F|_I$ is known by Lemma~\ref{lemma:diameter}.

Since $\Im z^n$ vanishes on $I$ and has normal derivative $n\sin(n\theta)$
on $S$, \eqref{eq:boundary} gives
\[
 Lf_n=2\Lambda_S^{\mathrm{DtN}}(1)\sin(n\theta)=2n\sin(n\theta).
\]
By symmetry $F$ is real on $I$. Thus Lemma~\ref{lem:basic} applied
to $1/\sigma$ gives $\Im F=v_\sigma^{f_n}$ in $\D_+$. Since the
positive tangent on $I$ points to the right, \eqref{eq:current} gives
$(\Lambda_{\partial\D_+}^{\mathrm{DtN}}(\sigma) f_n)|_I=-\partial_s(F|_I)$.
For every $h\in H^1_0(I)$, symmetry of $L$ and the full DtN map
together with \eqref{eq:arc_trace} gives
\begin{equation}\label{eq:mixed}
 \begin{aligned}
  2n\int_0^\pi f_h(e^{i\theta})\sin(n\theta)\dx[\theta]
  &=\pair{Lf_n}{f_h}_S
   =-\pair{\Lambda_{\partial\D_+}^{\mathrm{DtN}}(\sigma) f_n}{h}_{\partial\D_+}\\
  &=-\int_I h'(s)F(s)\dx[s].
 \end{aligned}
\end{equation}

The functions $\sin(n\theta)$, $n\ge1$, form an orthogonal basis of
$H^{1/2}_{00}(S)$ for the equivalent inner product induced by
$\Lambda_S^{\mathrm{DtN}}(1)$. Indeed, orthogonality to all of them
means that all Fourier sine coefficients vanish. Thus \eqref{eq:mixed}
recovers $f_h$ in $H^{1/2}_{00}(S)$ and \eqref{eq:arc_trace} gives the
current on $S$. By density this determines both for every
$h\in H^{1/2}_{00}(I)$.

\paragraph{Measurements on the diameter.}
Let $h\in H^1_0(I)$, set $v=v_\sigma^{h+f_h}$ in $\D_+$ and let $-u$
be a stream function of $v$ for $\sigma$. By \eqref{eq:current},
\eqref{eq:arc_trace} and Lemma~\ref{lem:extension}(b),
\[
 (\partial_\tau u)|_S
 =-(\Lambda_{\partial\D_+}^{\mathrm{DtN}}(\sigma)(h+f_h))|_S
 =\Lambda_S^{\mathrm{DtN}}(1)f_h
 =(\partial_\tau\Re\mathcal S_+f_h)|_S .
\]
Choose the constant in $u$ so that $u+iv$ and $\mathcal S_+f_h$
agree on $S$. Gluing gives a solution $G^h$ of \eqref{eq:exterior_system}
in the upper half-plane $\HH:=\{z\in\C:\Im z>0\}$ with
\[
 G^h\in H^1(r\D_+;\C)\quad(r>1),\qquad
 \Im G^h=h\text{ on }\R,\qquad
 G^h=\mathcal S_+f_h\text{ in }\HH\setminus\overline\D .
\]
Here $h$ is extended by zero to $\R\setminus I$. Across each open
interval where $h=0$ we extend $G^h$ by
$G^h(\bar z)=\overline{G^h(z)}$. As in Lemma~\ref{lemma:boundary}(a),
this gives a solution across the interval. By the symmetry in
Lemma~\ref{lem:extension}(b), $G^h=\mathcal S_+f_h$ for all $|z|>1$.
Thus the exterior values are known and vanish at infinity.

On $I$ we have $(\Lambda_{\partial\D_+}^{\mathrm{DtN}}(\sigma)(h+f_h))|_I=-\partial_s\Re G^h$.
For $h_1,h_2\in H^1_0(I)$, symmetry and \eqref{eq:arc_trace} thus give
\begin{equation}\label{eq:real_pair}
 \pair{\Lambda_{\partial\D_+}^{\mathrm{DtN}}(\sigma) h_1}{h_2}_{\partial\D_+}
 =\pair{Lf_{h_2}}{f_{h_1}}_S+\int_I h_2'(s)\Re G^{h_1}(s)\dx[s].
\end{equation}
To evaluate the integral when $\supp h_2$ lies strictly to the left of
$\supp h_1$, we expand $G^{h_1}$ in the functions $F_{n,0}$ by
successively matching derivatives at $-2$.

\begin{lemma}[An expansion on the diameter]\label{lem:upper_values}
Let $-1\le a<b\le1$ and let $h\in H^1_0(I)$ be supported in $[a,b]$.
Set $E_0:=G^h$ and define successively for $n=0,1,\ldots$
\[
 c_n:=\frac{E_n^{(n)}(-2)}{F_{n,0}^{(n)}(-2)},\qquad
 E_{n+1}:=E_n-c_nF_{n,0}.
\]
Then
\begin{equation}\label{eq:one_sided}
 G^h(s)=\sum_{n=0}^\infty c_n F_{n,0}(s)\qquad(-2<s<a)
\end{equation}
locally uniformly in $s$. In particular, $\Lambda_S^{\mathrm{DtN}}(\sigma)$ determines
$\pair{\Lambda_{\partial\D_+}^{\mathrm{DtN}}(\sigma) h_1}{h_2}_{\partial\D_+}$
for all $h_1,h_2\in H^1_0(I)$ with $\supp h_1\subseteq[a,b]$ and
$\supp h_2\subseteq[-1,a']$ for some $a'<a$.

If $h\ge0$, then $E_n/F_{n,0}$ is nondecreasing on $(-2,a)$ for
every $n\ge0$, and for every $n\ge1$ we have
\begin{equation}\label{eq:remainder}
 0\le E_n(s)\le E_1(t)\frac{F_{n,0}(s)}{F_{n,0}(t)}
 \qquad\text{for all }-2<s<t<a .
\end{equation}
\end{lemma}

\begin{proof}
By Lemma~\ref{lemma:boundary}(c), $F_{n,0}$ has order $n$ at $-2$.
Thus $E_n$ vanishes to order at least $n$ there by induction.
The exterior values determine the $c_n$, which are real by symmetry.

Suppose first that $h\ge0$. For $n\ge0$ and $\lambda\in\R\setminus\{0\}$
we show that $W:=E_n-\lambda F_{n,0}=u+iv$ cannot change from positive
to negative on $(-2,a)$. If $E_n/F_{n,0}$ decreased between two points,
choosing $\lambda\ne0$ strictly between the two values would give such
a change since $F_{n,0}>0$ there.

\emph{The winding number.}
The function $W$ solves \eqref{eq:exterior_system} in $\HH$ with
$v=h$ on $\R$. For $|z|>1$ it is holomorphic and symmetric.
Since $G^h$ vanishes at infinity, Lemma~\ref{lemma:boundary}(c) gives
$W(z)/z^n\to-\lambda$ as $|z|\to\infty$.
Choose $1<r<2$ with $W\ne0$ on $\partial(r\D)$.
By the argument principle the winding number of $W$ about zero on
$\partial(r\D)$ equals $n$ minus the number of zeros in $|z|>r$,
counted with multiplicity. Since $W$ has order at least $n$ at $-2$,
this winding number is nonpositive. By symmetry the change of argument
on the upper semicircle is half that on the full circle.

Choose $0<\delta<\min_{|z|=r}|W(z)|$. We claim that $v(z)\ge0$
for all $z\in r\D_+$ with $|W(z)|<\delta$.
Close the arc $W(re^{i\theta})$, $0\le\theta\le\pi$, by the upper
semicircle with diameter from $W(-r)$ to $W(r)$, using the constant
path if the endpoints agree (Figure~\ref{fig:expansion}).
On this semicircle the modulus attains its minimum at an endpoint
and the argument can be chosen in $[0,\pi]$. Thus the closed curve
$\gamma$ stays outside $\delta\D$ and its total change of argument
is at most $\pi$. Hence $\operatorname{wind}(\gamma,0)\le0$.

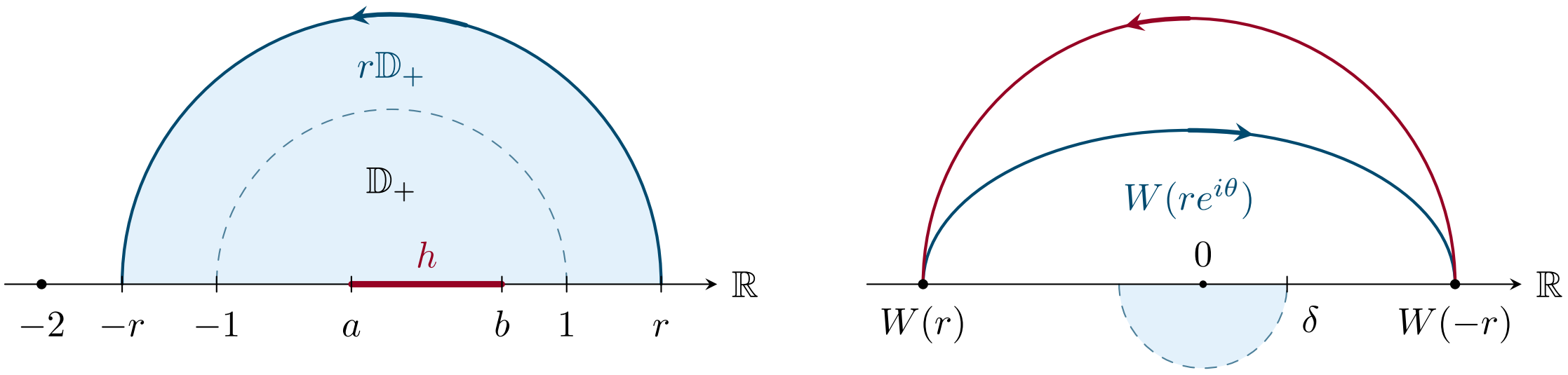
\begin{figure}[H]
\centering
\begin{tikzpicture}[x=1.65cm,y=1.65cm,font=\small,line cap=round,>=stealth]
\begin{scope}[xshift=-3.6cm]
\fill[GoetheLightBlue] (1.54,0) arc(0:180:1.54)--cycle;
\draw[GoetheBlue!70,dashed] (1,0) arc(0:180:1);
\draw[GoetheBlue,thick] (1.54,0) arc(0:180:1.54);
\draw[GoetheBlue,very thick,->] (74:1.54) arc(74:99:1.54);
\draw[->] (-2.21,0)--(1.86,0) node[right] {$\R$};
\draw[GoetheRed,line width=1.7pt] (-.23,0)--(.63,0) node[midway,above] {$h$};
\fill (-2,0) circle (1.35pt);
\node[below=1pt,text height=1.5ex,text depth=.25ex] at (-2,-.044) {$-2$};
\foreach \x/\lab in {-1.54/-r,-1/-1,-.23/a,.63/b,1/1,1.54/r}
 \draw (\x,.044)--(\x,-.044) node[below=1pt,text height=1.5ex,text depth=.25ex] {$\lab$};
\node[GoetheBlue] at (0,1.23) {$r\D_+$};
\node at (0,.57) {$\D_+$};
\end{scope}
\begin{scope}[xshift=4.05cm]
\fill[GoetheLightBlue] (-.48,0) arc(180:360:.48)--cycle;
\draw[GoetheBlue!70,dashed] (-.48,0) arc(180:360:.48);
\draw[->] (-1.92,0)--(1.82,0) node[right] {$\R$};
\draw[GoetheBlue,thick] (-1.60,0) arc(180:0:1.52 and .88);
\draw[GoetheBlue,very thick,->] (-.08,.88) arc(90:76:1.52 and .88);
\draw[GoetheRed,thick] (1.44,0) arc(0:180:1.52);
\draw[GoetheRed,very thick,->] (-.08,1.52) arc(90:104:1.52);
\fill (-1.60,0) circle (1.35pt) node[below=2pt] {$W(r)$};
\fill (1.44,0) circle (1.35pt) node[below=2pt] {$W(-r)$};
\fill (0,0) circle (1pt) node[above=1pt] {$0$};
\draw (.48,.044)--(.48,-.044) node[below right=0pt] {$\delta$};
\node[GoetheBlue] at (-.08,.49) {$W(re^{i\theta})$};
\end{scope}
\end{tikzpicture}
\caption{The upper half-disk $r\D_+$ and the curve $\gamma$ obtained
by closing the image of its semicircle (blue) with an upper semicircle
(red). The shaded lower half-disk contains the support of $\psi$.}
\label{fig:expansion}
\end{figure}

Let $\psi\in C_c^\infty(\C)$ be nonnegative with support in
$\{w\in\delta\D:\Im w<0\}$ and define $\Psi$ as in the proof of
Lemma~\ref{lem:winding}(a). Then $\Psi$ vanishes in a neighborhood
of the closed upper half-plane, in particular on the closing semicircle.
Since $v=h\ge0$ on the diameter and $W$ is continuous at $\pm r$,
$\Psi(u,v)$ has zero trace on the diameter and vanishes near both
endpoints. Arguing as in \eqref{eq:jacobian_energy} on $r\D_+$ with
conductivity $1/\sigma$ and using \eqref{eq:winding}, we obtain
\[
 0\le\int_{r\D_+}\psi(W)\det DW\dx[z]
 =\operatorname{wind}(\gamma,0)\int_\C\psi(w)\dx[w]\le0 .
\]
For any $w\in\delta\D$ with $\Im w<0$ choose $\psi$ with $\psi(w)>0$.
As in Lemma~\ref{lem:winding}(a), $W$ is then constant near every
preimage of $w$ in $r\D_+$. Thus the set of these preimages is both
open and closed in $r\D_+$ and hence empty by the values of $W$ on
the semicircle. This proves the claim.

\emph{Monotonicity.}
On any bounded Lipschitz domain the DtN pairing of nonnegative traces
$h_1,h_2$ with disjoint supports is nonpositive. Indeed,
$|v_\sigma^{h_1}-v_\sigma^{h_2}|$ has trace $h_1+h_2$, so the minimum
energy for $h_1+h_2$ is at most that for $h_1-h_2$.

Near each zero of $W$ in $(-r,a)$, continuity and the claim give
$v\ge0$ in a small upper half-disk with $v=0$ on its diameter.
Applying the preceding inequality to the trace of $v$ and nonnegative
test functions compactly supported in the open diameter gives
$\partial_s u=-\sigma\partial_\nu v\ge0$ there in distributions
by \eqref{eq:current}. Thus $u$ is nondecreasing near each zero. A change
from positive to negative would contradict this at the first intervening
zero. Since the exterior zeros are isolated, we may let $r$ increase to $2$.
This proves monotonicity on $(-2,a)$.

\emph{Convergence.}
For every $n\ge0$ we have
\[
 c_n=\lim_{s\downarrow-2}\frac{E_n(s)}{F_{n,0}(s)},\qquad
 E_{n+1}(s)=F_{n,0}(s)\left(\frac{E_n(s)}{F_{n,0}(s)}-c_n\right)
 \ge0\qquad(-2<s<a).
\]
Consequently, for every $n\ge1$ we have $c_n\ge0$ and
$0\le E_n\le E_1$ on $(-2,a)$.
Monotonicity now gives \eqref{eq:remainder}.
Fix $-2<a'<t<a$ and choose $\varepsilon>0$ with
$e^{2\varepsilon}(2+a')<2+t$. By \eqref{eq:growth}, for all sufficiently
large $n$,
\[
 0\le E_n(s)\le E_1(t)\left(e^{2\varepsilon}\frac{2+a'}{2+t}\right)^n
 \qquad\text{for all }-2<s\le a'.
\]
This proves \eqref{eq:one_sided} for $h\ge0$. For general $h$ apply the
result to its positive and negative parts and use linearity.
Applying \eqref{eq:one_sided} to $h=h_1$ gives the DtN pairing by
Lemma~\ref{lemma:diameter} and \eqref{eq:real_pair} since
$\supp h_2\subseteq[-1,a']\subset(-2,a)$.
\end{proof}

\begin{proof}[Proof of Theorem~\ref{thm:main}]
Write
\[
 b(h_1,h_2):=\pair{\Lambda_{\partial\D_+}^{\mathrm{DtN}}(\sigma)h_1}{h_2}_{\partial\D_+}
 \qquad\text{for }h_1,h_2\in H^{1/2}(\partial\D_+).
\]
We first determine $b(h_1,h_2)$ for $h_i\in H^1_0(\Gamma_i)$, where
$\Gamma_1,\Gamma_2$ are open boundary arcs with disjoint closures.
We may assume that $h_1$ and $h_2$ vanish at both corners.
Indeed, for a corner $p\in\Gamma_i$ and $r>0$ set
\[
 \varphi_r(z):=\max\{0,1-|z-p|/r\}
 \qquad\text{for }z\in\overline{\D_+}.
\]
This function vanishes outside $B_r(p)$ and satisfies
\[
 \int_{\D_+}|\varphi_r|^2\dx[z]\le\pi r^2,\qquad
 \int_{\D_+}|\nabla\varphi_r|^2\dx[z]\le\frac{|B_r(p)|}{r^2}=\pi.
\]
Thus $\varphi_r\rightharpoonup0$ in $H^1(\D_+)$ as $r\downarrow0$.
Hence the trace theorem gives
\[
 h_i-h_i(p)\varphi_r|_{\partial\D_+}\rightharpoonup h_i
 \qquad\text{in }H^{1/2}(\partial\D_+).
\]
For sufficiently small $r$ the function on the left belongs to
$H^1_0(\Gamma_i)$, vanishes at $p$ and agrees with $h_i$ near the
other corner. Since $b$ is weakly continuous in each argument, we
may treat the corners successively, keeping the other argument fixed.

We now split each $\Gamma_i$ at the corners. On each resulting arc
$J$ we have $h_i|_J\in H^1_0(J)$. Extending these restrictions by
zero and using bilinearity, we may thus assume that each arc lies
in $S$ or $I$. If both lie in $S$, we use the given local DtN map.
If one lies in $S$ and the other in $I$, we use \eqref{eq:arc_trace},
\eqref{eq:mixed} and symmetry. If both lie in $I$, we use
Lemma~\ref{lem:upper_values} and symmetry.

Now let $g_1,g_2\in\Ld^2(\partial\D_+)$ have disjoint supports.
Since each $g_i$ has zero mean, we can choose $h_i\in H^1(\partial\D_+)$
with $\partial_\tau h_i=g_i$. By \eqref{eq:ntd_to_dtn},
\begin{equation}\label{eq:reconstruct}
 \pair{g_2}{\Lambda_{\partial\D_+}^{\mathrm{NtD}}(1/\sigma)g_1}_{\partial\D_+}
 =b(h_1,h_2).
\end{equation}
For $\varphi\in H^1(\partial\D_+)$ consider
\[
 b(\varphi h_1,h_2)+b(\varphi h_2,h_1)-b(\varphi,h_1h_2).
\]
All products belong to $H^1(\partial\D_+)$ since
$H^1(\partial\D_+)\subset L^\infty(\partial\D_+)$.
The expression is linear in $\varphi$. Since $b$ is symmetric and
$b(1,\cdot)=0$, it is unchanged by adding a constant to either $h_i$.
The supports of $g_1$ and $g_2$ are disjoint, so every boundary point
lies in an open arc on which $h_1$ or $h_2$ is constant.
If $\varphi$ is compactly supported in such an arc, we may assume that
$h_1$ vanishes there, interchanging the indices if necessary. The first
term then vanishes. In the other two terms the first argument is supported
in $\supp\varphi$ and the second outside the arc. These sets lie in
open arcs with disjoint closures, so both terms are known.

A finite Lipschitz partition of unity subordinate to this cover
therefore determines the expression for $\varphi=1$, i.e.,
$2b(h_1,h_2)$ by symmetry.
Hence Lemma~\ref{lem:disjoint}(a) determines all pairings in
\eqref{eq:reconstruct}. By density and \eqref{eq:ntd_to_dtn} this gives
the full DtN map for $\sigma$.
\end{proof}

\subsection{Proof of Corollary~\ref{cor:simple}}\label{sec:transfer}

\begin{proof}[Conformal invariance]
Let $\Omega,\Sigma$ be as in Corollary~\ref{cor:simple} and
$\sigma\in L^\infty_+(\Omega)$. For a conformal bijection
$\psi\colon\Omega\to\Omega'$ onto a bounded Lipschitz domain put
$\widetilde\sigma=\sigma\circ\psi^{-1}$. Then
\begin{equation}\label{eq:transfer}
 \pair{\Lambda_\Sigma^{\mathrm{DtN}}(\sigma)h}{h}
 =\pair{\Lambda_{\psi(\Sigma)}^{\mathrm{DtN}}(\widetilde\sigma)
 (h\circ\psi^{-1})}{h\circ\psi^{-1}}
 \qquad(h\in H^{1/2}_{00}(\Sigma)).
\end{equation}
Indeed, for $u\in H^1(\Omega)\cap L^\infty(\Omega)$ the local chain
rule and a change of variables give
\[
 \int_{\Omega'}\widetilde\sigma|\nabla(u\circ\psi^{-1})|^2\dx
 =\int_\Omega\sigma|\nabla u|^2\dx
\]
since $D\psi$ is a scalar times a rotation. Thus composition with
$\psi^{-1}$ maps the bounded $H^1$ functions bijectively onto those
on $\Omega'$. Fix a disk $B\Subset\Omega$. By Poincar\'e's inequality,
\[
 \norm{\nabla u}_{L^2(\Omega)}+\norm u_{L^2(B)}
\]
is an equivalent norm on $H^1(\Omega)$, and likewise on $\Omega'$
with $\psi(B)$ in place of $B$. The gradient norms agree by the
identity above for conductivity one. The local $L^2$ norms are
equivalent since $|\psi'|$ is bounded above and away from zero on $B$.
By truncation, bounded functions are dense in both $H^1$ spaces.
Thus composition is an isomorphism and the energy identity holds for
all $u\in H^1(\Omega)$. This isomorphism maps $C_c^\infty(\Omega)$ onto $C_c^\infty(\Omega')$,
hence also $H^1_0(\Omega)$ onto $H^1_0(\Omega')$. Thus $h\circ\psi^{-1}$
is well defined by composing any lift of $h$ with $\psi^{-1}$ and taking
its trace. By Carath\'eodory's theorem $\psi$ extends homeomorphically
to the boundary. The cutoff argument in Section~\ref{sec:quot} thus gives
an isomorphism of the two local trace spaces. Minimizing at fixed trace
proves \eqref{eq:transfer}.

\emph{Local Dirichlet data.}
Choose an open arc $\Gamma\subseteq\Sigma$ with distinct endpoints.
By the Riemann mapping theorem we may choose $\psi\colon\Omega\to\D_+$
with $\psi(\Gamma)=S$. Indeed, a disk automorphism between two Riemann
maps lets us prescribe the images of the endpoints and one point of
$\Gamma$ in cyclic order. Restricting the DtN form to
$H^{1/2}_{00}(\Gamma)$ and using \eqref{eq:transfer} and polarization
gives the local DtN on $S$. Theorem~\ref{thm:main} gives the full DtN
on $\partial\D_+$, hence by \eqref{eq:transfer} on $\partial\Omega$.

\emph{Local Neumann data.}
Testing the NtD form on zero extensions of currents in $\Ld^2(\Gamma)$
gives the local NtD on $\Gamma$ by density. Lemma~\ref{lem:duality}
gives the local DtN for $1/\sigma$ on $\Gamma$, hence the full DtN for
$1/\sigma$ by the preceding argument. Applying Lemma~\ref{lem:duality}
on $\partial\Omega$ gives the full NtD for $\sigma$.

In either case the full DtN for $\sigma$ or $1/\sigma$ is known.
The uniqueness theorem of Astala and P\"aiv\"arinta
\cite[Theorem~1]{astala2006calderon} gives the assertion.
\end{proof}

\section{From local measurements to a weighted conductivity problem}\label{sec:reduction}

Let $\Omega$ and $\Sigma$ be as in Theorems~\ref{th:dir} and~\ref{th:neu}.
We attach a region of conductivity one along the measured boundary
and take the unit circle as the outer boundary of the enlarged domain.
The remaining boundary is grounded for the local DtN and insulated
for the local NtD.
We reduce both cases to the same problem with an insulated inner boundary.

\subsection{Energy from local current measurements}\label{sec:energy}

Let $\Omega\subset\R^d$, $d\ge2$, be a bounded domain and let
$\Sigma\subseteq\partial\Omega$ be relatively open. We use the definitions
of Sections~\ref{sec:quot} and~\ref{sec:neumann} in dimension $d$.
In \eqref{eq:Neumann} we use the quotient trace and in boundary
pairings we omit the trace notation.

\begin{lemma}[Energy duality]\label{lem:duality_energy}
Let $\sigma\in L^\infty_+(\Omega)$ and let $K\subseteq\Sigma$ be compact.
For every $F\in H^1(\Omega)\cap L^\infty(\Omega)$ we have
\begin{equation}\label{eq:free}
 \min_{v\in F+V_K}\int_\Omega\sigma|\nabla v|^2\dx
 =\max_{g\in\widetilde H^{-1/2}_\diamond(K)}
  \big(2\pair{g}{F}-\pair{g}{\Lambda_\Sigma^{\mathrm{NtD}}(\sigma)g}\big).
\end{equation}
The maximum is attained at a unique current, which admits an
$H^1(\Omega)$ solution of \eqref{eq:Neumann}.
\end{lemma}

\begin{proof}
By the definition of $V_K$ we may take a minimizing sequence
agreeing with $F$ near $K$. Truncating at $\pm\norm F_{L^\infty(\Omega)}$
preserves this agreement and does not increase the energy.
Weak compactness in $H^1(\Omega)$ gives a bounded minimizer $u\in F+V_K$.

As $H^1_0(\Omega)\subseteq V_K$, $u$ solves the conductivity equation.
Its current $g=\Lambda_{\partial\Omega}^{\mathrm{DtN}}(\sigma)
(u|_{\partial\Omega})$ annihilates the traces of $V_K$ by minimality,
so $g\in\widetilde H^{-1/2}_\diamond(K)$. For $q\in\widetilde H^{-1/2}_\diamond(K)$ we have
$\pair{q}{F}=\pair{q}{u}=\pair{q}{\Lambda_\Sigma^{\mathrm{NtD}}(\sigma)g}$
since $u-F\in V_K$. Completing the square gives
\[
 2\pair{q}{F}-\pair{q}{\Lambda_\Sigma^{\mathrm{NtD}}(\sigma)q}
 =\int_\Omega\sigma|\nabla u|^2\dx
  -\pair{q-g}{\Lambda_\Sigma^{\mathrm{NtD}}(\sigma)(q-g)} .
\]
Thus $g$ is the unique maximizer and $u$ solves \eqref{eq:Neumann}
for this current.
\end{proof}

Let $g\in\Hd^{-1/2}(\partial\Omega)$ be supported on $K$.
If $u\in H^1(\Omega)$ solves \eqref{eq:Neumann}, then
$g=\Lambda_{\partial\Omega}^{\mathrm{DtN}}(\sigma)(u|_{\partial\Omega})$
by \eqref{eq:full_dtn}. Hence $g\in\widetilde H^{-1/2}_\diamond(K)$ and
\[
 \pair{g}{\Lambda_\Sigma^{\mathrm{NtD}}(\sigma)g}
 =\pair{g}{u}=\int_\Omega\sigma|\nabla u|^2\dx .
\]
The maximizer in \eqref{eq:free} admits such a solution.
To determine the minimum it therefore suffices to know, for each
$g$ as above, whether \eqref{eq:Neumann} is solvable in $H^1(\Omega)$
and, if so, the power $\pair{g}{u}$.
These data for all compact $K\subseteq\Sigma$ also suffice in
Theorem~\ref{th:neu}, since its proof uses the local NtD only to
determine the minima in \eqref{eq:attach} below.

\subsection{Extension to the outer circle}\label{sec:geometry}

We return to the planar case. In Section~\ref{sec:mixed} we extended
the half-disk across $S$ by a region of conductivity one.
For $h\in H^{1/2}_{00}(I)$ the solution $f_h$ of \eqref{eq:arc_trace}
minimizes the sum of the two Dirichlet integrals
\[
 \pair{\Lambda_{\partial\D_+}^{\mathrm{DtN}}(\sigma)(h+f)}{h+f}
 +\int_{\HH\setminus\overline\D}|\nabla\Im\mathcal S_+f|^2\dx[z]
\]
over the common voltage $f\in H^{1/2}_{00}(S)$. Indeed, by
Lemma~\ref{lem:extension} and inversion in the unit circle, the second
integral equals $\pair{\Lambda_S^{\mathrm{DtN}}(1)f}{f}_S$.
We use the same minimization principle on $\Omega$.

\paragraph{The geometric assumption.}
A relatively open $\Sigma\subseteq\partial\Omega$ contains a nondegenerate
continuum if and only if it meets a component $P$ of $\partial\Omega$
with at least two points. For the nontrivial direction take a closed ball centered
at $x\in P\cap\Sigma$ missing $\partial\Omega\setminus\Sigma$ and some
$y\in P$. Write $B$ for this closed ball. For $n\ge1$ let $K_n$
consist of the points of $P\cap B$ that can be joined to $x$ in
$P\cap B$ by a finite chain of steps shorter than $1/n$.
Then $K_n$ is relatively open and closed in $P\cap B$ and meets
$\partial B$, since otherwise it would be open and closed in $P$.
The decreasing compact sets $K_n$ have an intersection containing $x$
and a point of $\partial B$. This intersection is connected. Indeed,
if it were the union of two disjoint nonempty compact sets, two
neighborhoods of these sets at positive distance from one another
would cover $K_n$ for large $n$, contradicting the chain property.

\paragraph{The outer energies.}
Let $U\subseteq\D$ be a domain containing $\{z:1/2<|z|<1\}$.
For $\widetilde\sigma\in L^\infty_+(U)$ and $h\in C^\infty(\partial\D)$
we use the notation $E_{\widetilde\sigma}(h)$ for either of the
following two infima.
\begin{equation}\label{eq:outer}
 E_{\widetilde\sigma}(h)=\inf_v\int_U\widetilde\sigma|\nabla v|^2\dx,\qquad
 \begin{cases}
  v\in H+H^1_0(U) &\text{(D), grounding},\\
  v\in H^1(U),\ v|_{\partial\D}=h &\text{(N), insulation}.
 \end{cases}
\end{equation}
We take the trace on $\partial\D$ from the annulus $1/2<|z|<1$.
In \textup{(D)} choose $H\in C^\infty(\overline\D)$ with
$H|_{\partial\D}=h$ and $H=0$ near $\tfrac12\overline\D$.
Any two such lifts differ on $U$ by an element of $H^1_0(U)$.
Thus in \textup{(D)} we prescribe zero voltage on $\partial U\setminus\partial\D$,
whereas in \textup{(N)} the voltage there is free.

\begin{lemma}[Extension to the outer circle]\label{lem:attach}
Let $\Omega$ and $\Sigma$ be as in Theorems~\ref{th:dir} and~\ref{th:neu}.
There exist a domain $U$ as above and a conformal bijection
$\psi\colon\Omega\to\Omega'\subseteq U\cap\tfrac12\D$, both depending
only on $\Omega$ and $\Sigma$, with the following property.
For every $\sigma\in L^\infty_+(\Omega)$ put
\[
 \widetilde\sigma=\sigma\circ\psi^{-1}\quad\text{in }\Omega',\qquad
 \widetilde\sigma=1\quad\text{on }U\setminus\Omega'.
\]
For every $h\in C^\infty(\partial\D)$ the local DtN determines
$E_{\widetilde\sigma}(h)$ in \textup{(D)} and the local NtD determines
$E_{\widetilde\sigma}(h)$ in \textup{(N)}.
\end{lemma}

\begin{proof}
\emph{Choice of the domain.}
Choose a nondegenerate continuum $\Gamma\subseteq\Sigma$.
Let $Q$ be the component of $\widehat\C\setminus\Gamma$ containing
$\Omega$, where $\widehat\C$ denotes the Riemann sphere.
Its complement is connected since the closure of each other
component meets $\Gamma$. Thus $Q$ is simply connected and has a
conformal map $\psi$ onto $\{|z|<1/2\}$.
Since $\Omega\subseteq Q$ and $\Gamma\subseteq\partial\Omega$,
we have $\partial Q=\Gamma$ and $\overline\Omega\setminus\Gamma\subset Q$.
The compact set $\partial\Omega\setminus\Sigma$ thus lies in $Q$.
Choose $0<r<1/2$ such that $\psi(\partial\Omega\setminus\Sigma)\subset r\D$
and put
\[
 \Omega'=\psi(\Omega),\qquad
 U=\Omega'\cup\{r<|z|<1\},\qquad K=\partial\Omega\setminus\psi^{-1}(r\D).
\]
Here $K$ is a compact subset of $\Sigma$. As points of $\Omega$
approach $\Gamma$, their images leave every compact subset of
$\tfrac12\D$ by continuity of $\psi^{-1}$. Hence the two open sets
in the union overlap and $U$ is connected. Since $\Gamma\subseteq K$,
$\psi$ is defined on a neighborhood of $\overline\Omega\setminus K$ and
\begin{equation}\label{eq:interface}
 \psi(\partial\Omega\setminus K)\cap U=\emptyset .
\end{equation}
Indeed, for $x\in\partial\Omega\setminus K$ we have $|\psi(x)|<r$
by the choice of $K$ and $\psi(x)\notin\Omega'$ by injectivity.

\emph{Minimization in two steps.}
For bounded $v\in H^1(\Omega')$ the same change of variables as in
Section~\ref{sec:transfer} gives
\begin{equation}\label{eq:conformal}
 \int_{\Omega'}\widetilde\sigma|\nabla v|^2\dx[y]
 =\int_\Omega\sigma|\nabla(v\circ\psi)|^2\dx .
\end{equation}
In particular $v\mapsto v\circ\psi$ maps $H^1(\Omega')\cap L^\infty(\Omega')$
bijectively onto $H^1(\Omega)\cap L^\infty(\Omega)$ by the local
chain rule and boundedness of both domains.
In \textup{(D)} it suffices by density to take $v=H+\varphi$
with $\varphi\in C_c^\infty(U)$. In \textup{(N)} it suffices by
truncation to take bounded competitors in \eqref{eq:outer}.
Put $F=v\circ\psi$ on $\Omega$. In the respective classes we have
\begin{equation}\label{eq:attach}
 E_{\widetilde\sigma}(h)
 =\inf_v\left(\int_{U\setminus\Omega'}|\nabla v|^2\dx[y]+
 \begin{cases}
 \pair{\Lambda_\Sigma^{\mathrm{DtN}}(\sigma)f}{f},\quad f=F|_{\partial\Omega}
                    &\text{in (D)},\\
 \displaystyle\min_{\eta\in V_K}\int_\Omega\sigma|\nabla(F+\eta)|^2\dx &\text{in (N)}.
 \end{cases}\right)
\end{equation}
The integral over $U\setminus\Omega'$ includes $\partial\Omega'\cap U$,
which may have positive area.
To prove \eqref{eq:attach}, for each $v$ we further minimize over changes inside $\Omega'$.
This leaves the infimum unchanged provided the changes are
admissible and include zero.

In \textup{(D)} we have $F=\varphi\circ\psi$ on $\Omega$. By
\eqref{eq:interface} and compactness of $\supp\varphi$ in $U$, $F$
vanishes near each point of $\partial\Omega\setminus K$.
Thus $\supp F\cap\partial\Omega\subseteq K$ and $f\in H^{1/2}_{00}(\Sigma)$.
Add arbitrary functions from
$C_c^\infty(\Omega')$ extended by zero to $U$. These pull back
bijectively to $C_c^\infty(\Omega)$ and yield the Dirichlet term
in \eqref{eq:attach} by density and \eqref{eq:conformal}.

In \textup{(N)} add $\eta\circ\psi^{-1}$ on $\Omega'$ and zero
elsewhere, with $\eta\in H^1(\Omega)\cap L^\infty(\Omega)$ vanishing
near $K$. Then $\psi(\supp\eta)$ is compact and
$\psi(\supp\eta)\cap U\subseteq\Omega'$ by \eqref{eq:interface}.
Thus the extension vanishes near each point of $\partial\Omega'\cap U$,
belongs to $H^1(U)$ by \eqref{eq:conformal} and has zero outer trace.
Bounded functions vanishing near $K$ are dense in $V_K$ by truncation.
By \eqref{eq:free} the local NtD determines the minimum in~\eqref{eq:attach}.
\end{proof}

\begin{samepage}
\begin{example}[An ellipse with an interior slit]\label{ex:ellipse}
Figure~\ref{fig:ellipse} illustrates the construction in Lemma~\ref{lem:attach} for a domain
with an accessible interior slit. Let
\[
 \Sigma:=[-1,1]\times\{0\},\qquad
 \Omega:=\left\{(x,y)\in\R^2:
 \frac{x^2}{(5/3)^2}+\frac{y^2}{(4/3)^2}<1\right\}\setminus\Sigma .
\]
For $\Gamma=\Sigma$ we can choose $\psi$ with the explicit inverse
\[
 \psi^{-1}(z)=z+\frac{1}{4z},\qquad
 \Omega'=\{z\in\C:1/6<|z|<1/2\},\qquad U=\{z\in\C:1/6<|z|<1\}.
\]
Here $\psi^{-1}(0)=\infty$. For $w\in\C$ the two roots of $z+1/(4z)=w$
have product $1/4$. A root has modulus $1/2$ precisely when $w\in\Sigma$.
The two semicircles of $|z|=1/2$ correspond to the two sides of the
slit. Since $\psi^{-1}(\tfrac16 e^{i\theta})=\tfrac53\cos\theta-i\tfrac43\sin\theta$,
the ellipse becomes the inaccessible inner circle. Thus any
$1/6<r<1/2$ gives $K=\Sigma$.

\begin{figure}[H]
\centering
\begin{tikzpicture}[font=\small,line cap=round]
\begin{scope}[xshift=-5.15cm]
\draw[GoetheBlue,thick,fill=GoetheBlue!8] (0,0) ellipse (1.75 and 1.4);
\draw[GoetheRed,very thick] (-1.05,0)--(1.05,0);
\node[GoetheRed,below] at (0,-.08) {$\Sigma$};
\node at (0,.67) {$\Omega$};
\node at (0,-1.89) {Ellipse with an interior slit};
\end{scope}
\draw[->,thick] (-3.08,0)--(-1.75,0) node[midway,above] {$\psi$};
\begin{scope}
\draw[GoetheRed,very thick,fill=GoetheBlue!8] (0,0) circle (1.36);
\draw[GoetheBlue,thick,fill=white] (0,0) circle (.45333);
\node at (0,.88) {$\Omega'$};
\node at (0,-1.89) {Image of $\Omega$};
\end{scope}
\draw[->,thick] (1.74,0)--(3.28,0) node[midway,above] {extend};
\begin{scope}[xshift=5.1cm]
\draw[GoetheRed,very thick,fill=GoetheRed!7] (0,0) circle (1.46);
\draw[GoetheRed,dashed,fill=GoetheBlue!8] (0,0) circle (.73);
\draw[GoetheBlue,thick,fill=white] (0,0) circle (.24333);
\node at (0,1.05) {$\widetilde\sigma=1$};
\node[GoetheRed] at (1.75,.65) {$\partial\D$};
\node at (0,-1.89) {Outer measurements on $\partial\D$};
\end{scope}
\end{tikzpicture}
\caption{Conformal map of the slit ellipse and extension to the outer circle.}
\label{fig:ellipse}
\end{figure}
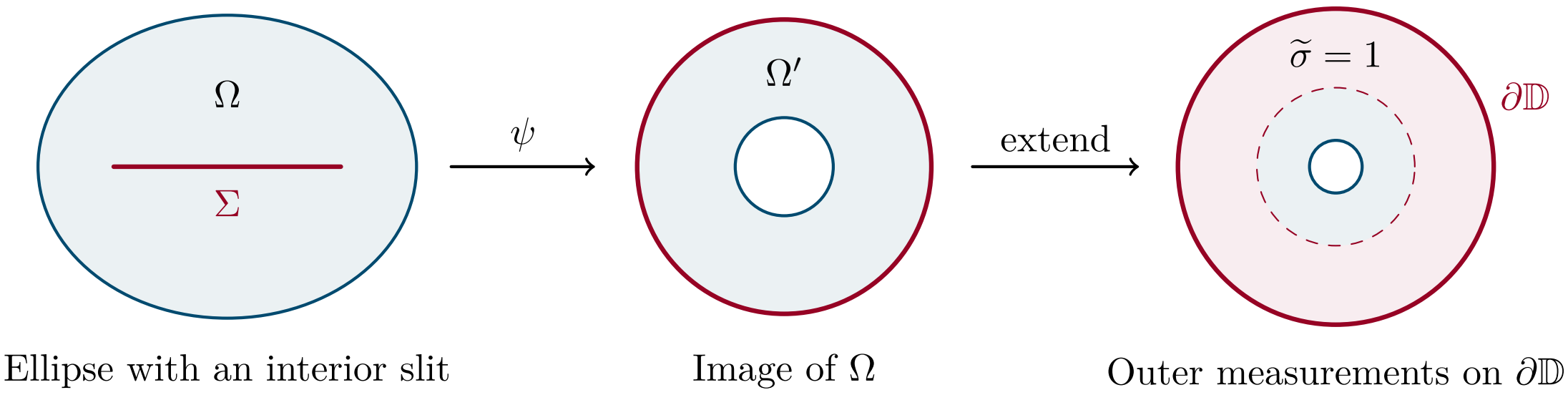
\end{example}
\end{samepage}

\subsection{Reduction to an insulated inner boundary}\label{sec:weighted}

To see why we change the conductivity in \textup{(D)}, take
$U=\{z:r<|z|<1\}$ with $0<r<1/2$ and $\widetilde\sigma=1$ on $U$.
The minimizer in \textup{(D)} for $h=1$ is
$w(z)=\log(|z|/r)/\log(1/r)$. It has no single-valued stream function since
$\int_{|z|=s}J\nabla w\cdot\tau\dx[\ell]=2\pi/\log(1/r)$
for $r<s<1$, where $\mathrm d\ell$ denotes arclength and $\tau$ points
counterclockwise.

As we will show in Lemma~\ref{lem:weighted}, dividing the voltage by $w$
reduces \textup{(D)} to a problem with an insulated inner boundary
and conductivity
\[
 \rho:=\widetilde\sigma w^2.
\]
As the annulus example shows, $\rho$ may approach zero at the inner boundary.

We therefore consider a domain $U\subseteq\D$ containing an outer collar
$C=\{z:r_0<|z|<1\}$, $0<r_0<1$, and a conductivity $\rho$ satisfying
\begin{equation}\label{eq:weight_assumptions}
 \rho\in L^\infty(U),\qquad \rho>0\ \text{a.e.},\qquad
 1/\rho\in L^\infty_{\rm loc}(U),\qquad 1/\rho\in L^\infty(C).
\end{equation}
For $h\in H^{1/2}(\partial\D)$ set
\begin{equation}\label{eq:weighted_energy}
 \pair{Ah}{h}=\min_{u|_{\partial\D}=h}\int_U\rho|\nabla u|^2\dx,
 \quad u\in H^1_{\rm loc}(U),\quad u|_C\in H^1(C),\quad
 \sqrt\rho\,\nabla u\in L^2(U;\R^2).
\end{equation}
We call the class of functions in \eqref{eq:weighted_energy} without
the trace constraint the \emph{energy space} and equip it with the norm
\[
 u\mapsto\left(\int_U\rho|\nabla u|^2\dx+
 \left|\int_{\partial\D}u\dx[s]\right|^2\right)^{1/2}.
\]
This is a Hilbert space. Indeed, the positive lower bound on $\rho$
in $C$ and Poincar\'e's inequality with mean on $\partial\D$ give convergence of
Cauchy sequences in $H^1(C)$. By \eqref{eq:weight_assumptions} and
Poincar\'e's inequality along chains of overlapping balls they also
converge in $H^1_{\rm loc}(U)$. The weighted gradient of the limit
is the $L^2(U;\R^2)$ limit of the weighted gradients.

The outer trace is continuous and has a bounded linear right inverse
by the trace theorem on $C$ and a cutoff. Since the trace fixes the
boundary integral in the norm, projecting such a lift of $h$ onto the
orthogonal complement of the kernel of the trace gives the unique
minimizer in \eqref{eq:weighted_energy}. It depends linearly and
continuously on $h$. Polarization thus defines a bounded symmetric operator
$A\colon H^{1/2}(\partial\D)\to H^{-1/2}(\partial\D)$.

\begin{lemma}[A change of conductivity]\label{lem:weighted}
Let $U$ and $\widetilde\sigma$ be as in Lemma~\ref{lem:attach}.
In either case \textup{(D)} or \textup{(N)}, let $w$ be the unique
minimizer in \eqref{eq:outer} for $h=1$.
Then $\rho:=\widetilde\sigma w^2$ satisfies
\eqref{eq:weight_assumptions} for every $r_0\in(1/2,1)$, and
for every $h\in C^\infty(\partial\D)$,
\begin{equation}\label{eq:transform}
 \pair{Ah}{h}=E_{\widetilde\sigma}(h)
 -\tfrac14\big(E_{\widetilde\sigma}(1+h^2)-E_{\widetilde\sigma}(1-h^2)\big).
\end{equation}
Thus the values $E_{\widetilde\sigma}(h)$ for all $h\in C^\infty(\partial\D)$
determine $A$. For fixed $U$, the weight $\rho$ uniquely determines
$\widetilde\sigma$. In \textup{(N)} we have $w=1$.
\end{lemma}

\begin{proof}
In \textup{(N)} the constant one is the unique minimizer for $h=1$
since $U$ is connected. Truncation at $\pm\norm h_{L^\infty(\partial\D)}$
in \eqref{eq:weighted_energy} gives competitors in $H^1(U)$ since
$\rho=\widetilde\sigma$ is bounded below. Thus the two energies agree.
The correction in \eqref{eq:transform} vanishes by invariance of
the energy under addition of constants and change of sign.

In \textup{(D)} Friedrichs' inequality on $H^1_0(U)$ gives a unique
minimizer in \eqref{eq:outer} depending linearly on $h$.
Truncating $w$ to $[0,1]$ preserves admissibility. Indeed, take
a lift of one between zero and one, approximate the zero-trace
part by compactly supported smooth functions and use continuity
of truncation in $H^1(U)$. Thus $0\le w\le1$. Since the outer trace
is one, the interior Harnack inequality gives positive lower
bounds on compact subsets. Since $\widetilde\sigma=1$ on $1/2<|z|<1$,
comparison with $\log(2|z|)/\log 2$ there gives
$w\ge\log(2r_0)/\log 2>0$ on $C$.
Hence $\rho$ satisfies \eqref{eq:weight_assumptions}.

\emph{The energy identity.}
Let $u$ be a bounded competitor in \eqref{eq:weighted_energy} for
$h\in C^\infty(\partial\D)$. Then $wu,wu^2\in H^1(U)$ since
$w\nabla u\in L^2(U;\R^2)$.
We claim that $wu^j$ is admissible in \textup{(D)} for $h^j$, $j=1,2$.
Recall that if $f\in H^1(U)$ and $|f|\le g$ a.e.\ for some
$g\in H^1_0(U)$, then $f\in H^1_0(U)$. Indeed, choose
$g_n\in C_c^\infty(U)$ converging to $g$ in $H^1(U)$. By continuity
of the minimum and maximum in $H^1(U)$, the compactly supported functions
$\max\{-|g_n|,\min\{f,|g_n|\}\}$ converge to $f$ in $H^1(U)$.

Choose $0\le\chi\le1$ in $C^\infty(\overline\D)$ equal to one near
$\partial\D$ and zero near $r_0\overline\D$. Since $w-\chi\in H^1_0(U)$,
also $(1-\chi)w\in H^1_0(U)$. Hence
\[
 |(1-\chi)wu^j|\le \norm{u}_{L^\infty(U)}^j(1-\chi)w
 \quad\Longrightarrow\quad (1-\chi)wu^j\in H^1_0(U).
\]
The remaining term $\chi wu^j$ is admissible for $h^j$ by the trace
theorem on $C$ and zero extension.

Expanding the square gives
\[
 \int_U\widetilde\sigma|\nabla(wu)|^2\dx
 =\int_U\rho|\nabla u|^2\dx+
   \int_U\widetilde\sigma\nabla w\cdot\nabla(wu^2)\dx .
\]
In the last term we can replace $wu^2$ by the minimizer for $h^2$
in \eqref{eq:outer} since their difference lies in $H^1_0(U)$.
By polarization this term is the correction in \eqref{eq:transform}.
In \eqref{eq:weighted_energy} it suffices by truncation to consider
bounded $u$. Conversely, for a lift $H$ of $h$ as in \eqref{eq:outer}
and every $\varphi\in C_c^\infty(U)$, the lower bounds on $w$ give
$u=(H+\varphi)/w\in H^1(U)\cap L^\infty(U)$. Thus taking infima
gives \eqref{eq:transform}. Polarization and density of smooth
traces determine $A$.

\emph{Recovery of $\widetilde\sigma$.}
Since $w$ is locally bounded away from zero, $1/w\in H^1_{\rm loc}(U)$
and
\[
 \rho\nabla(1/w)=-\widetilde\sigma\nabla w,\qquad
 \nabla\cdot(\rho\nabla(1/w))=0\quad\text{in }U .
\]
On $C$ we have $1/w=1/\sqrt\rho$ since $\widetilde\sigma=1$ there.
Since $\rho,1/\rho\in L^\infty_{\rm loc}(U)$, we may apply
\cite[Corollary~2.2]{alessandrini1994elliptic} to the difference of two
such solutions on a chain of overlapping disks compactly contained in $U$.
Thus $\rho$ determines $1/w$ throughout $U$ and hence
$\widetilde\sigma=\rho/w^2$.
\end{proof}

It remains to show that the operator $A$ determines the weight $\rho$.

\begin{proposition}[Uniqueness from the outer circle]\label{prop:outer}
Let $U\subseteq\D$ be a domain containing an outer collar $C$.
If $\rho_1,\rho_2$ satisfy \eqref{eq:weight_assumptions} and their
operators in \eqref{eq:weighted_energy} agree, then
$\rho_1=\rho_2$ a.e.\ in $U$.
\end{proposition}

We prove Proposition~\ref{prop:outer} in Section~\ref{sec:uniqueness}
and use it in Section~\ref{sec:final} to complete the proofs of
Theorems~\ref{th:dir} and~\ref{th:neu}.

\section{Uniqueness from measurements on the outer circle}\label{sec:uniqueness}

Let $U\subseteq\D$ be a domain containing an outer collar $C$,
let $\rho$ satisfy \eqref{eq:weight_assumptions}, and define $A$
by \eqref{eq:weighted_energy}.
Put $U_\infty:=\C\setminus(\D\setminus U)$ and extend $\rho$ by one
outside $\D$. Then $U_\infty$ is connected, $\partial\D\subset U_\infty$
and $\rho,1/\rho\in L^\infty_{\rm loc}(U_\infty)$.

As in Section~\ref{sec:boundary}, we first construct global solutions
whose exterior values are determined by the measurements. Here we
prescribe exponential behavior at infinity and use an equation in the
complex parameter to determine the interior values.

\subsection{Global solutions and their exterior values}\label{sec:wind}

We first show that insulation gives a single-valued stream function
even when $U$ is multiply connected.

\begin{lemma}[Stream functions of weighted energy minimizers]\label{lem:minimizer}
Let $h\in H^{1/2}(\partial\D)$ and let $u$ be the minimizer in
\eqref{eq:weighted_energy}. For every
$\varphi$ in the energy space,
\begin{equation}\label{eq:flux}
 \pair{Ah}{\varphi|_{\partial\D}}=\int_U\rho\nabla u\cdot\nabla\varphi\dx .
\end{equation}
There is a unique $v\in H^1(\D)$ of mean zero on $\partial\D$ such that
\begin{equation}\label{eq:globalstream}
 \nabla v=\rho J\nabla u\quad\text{a.e.\ in }U,\qquad
 \nabla v=0\quad\text{a.e.\ on }\D\setminus U .
\end{equation}
Then $\partial_\theta(v|_{\partial\D})=Ah$ in $H^{-1/2}(\partial\D)$.
The functions $u$ and $v$ depend linearly and continuously on $h$
in the energy space and $H^1(\D)$, respectively.
\end{lemma}

\begin{proof}
Polarization and minimality give \eqref{eq:flux}.
Since $\rho$ is bounded, the zero extension of $\rho\nabla u$ to
$\D$ belongs to $L^2(\D;\R^2)$. It is divergence-free by \eqref{eq:flux}.
Rotating this field by $J$ gives a curl-free field, hence the gradient
of some $v\in H^1(\D)$ by the proof of Lemma~\ref{lem:stream}.
This gives \eqref{eq:globalstream}. The boundary identity follows
from \eqref{eq:tangent} and \eqref{eq:flux} since $-J\nabla v$ is the
zero extension of $\rho\nabla u$. Poincar\'e's inequality with zero
boundary mean gives the assertion on continuous dependence.
\end{proof}

In Section~\ref{sec:half} the voltage was the imaginary part of $F$.
Here we take $F=u+iv$ with voltage $u$ and stream function $v$ for $\rho$.

\begin{definition}[Global solutions on $U_\infty$]
We call $F=u+iv\in H^1_{\rm loc}(U_\infty;\C)$ a \emph{global solution}
if $u|_C\in H^1(C)$ and, with $h=u|_{\partial\D}$,
\[
 \nabla v=\rho J\nabla u\quad\text{a.e.\ in }U_\infty,\qquad
 \int_U\rho|\nabla u|^2\dx=\pair{Ah}{h}.
\]
\end{definition}

By Lemma~\ref{lem:minimizer} the global solutions form a real
vector space. They are continuous by Lemma~\ref{lem:basic} on disks
compactly contained in $U_\infty$, and holomorphic for $|z|>1$.

\begin{lemma}[Global solutions with CGO asymptotics]\label{lem:cgo}
For every $k,c\in\C$ there exists a unique global solution
$F_c(\cdot,k)$ satisfying
\begin{equation}\label{eq:inf}
 e^{-kz}F_c(z,k)\longrightarrow c\qquad (|z|\to\infty).
\end{equation}
Given $k,c\in\C$, the operator $A$ determines $F_c(z,k)$ for all $|z|>1$.
The solution depends real-linearly on $c$ and real-analytically
on $(\Re k,\Im k)$ in $H^1_{\rm loc}(U_\infty;\C)$ and locally
uniformly in $z$. We have $F_c(z,0)=c$. If $c\ne0$, then
$F_c(\cdot,k)$ has no zeros in $U_\infty$.
\end{lemma}

\begin{proof}
\emph{Uniqueness and absence of zeros.}
For a global solution $F=u+iv$ and $r>1$ put $U_r=U_\infty\cap r\D$.
The outer collar ensures that $U_r$ is connected.
For every $\varphi\in H^1_{\rm loc}(U_r)$ whose restriction to $U$
belongs to the energy space and whose restriction to $1<|z|<r$
belongs to $H^1$ on this annulus, we have
\begin{equation}\label{eq:outer_test}
 \int_{U_r}\rho\nabla u\cdot\nabla\varphi\dx[z]
 =\int_{\partial(r\D)}\varphi\,\partial_\tau v\dx[s] .
\end{equation}
Indeed, by Lemma~\ref{lem:minimizer} the integral
over $U$ equals $\pair{\partial_\theta v}{\varphi}$ on $\partial\D$.
On the annulus use $\nabla u=-J\nabla v$ and \eqref{eq:tangent}.
The terms on $\partial\D$ cancel by the opposite orientations.

If $F\ne0$ on $\partial(r\D)$, choose $\psi$ and $\Psi$ as in the
proof of Lemma~\ref{lem:winding}(a). Since $\nabla v=\rho J\nabla u$,
the chain rule gives
\[
 \sqrt\rho\,|\nabla(\Psi(u,v))|
 \le \norm{\nabla\Psi}_{L^\infty(\R^2)}(1+\rho)\sqrt\rho\,|\nabla u|
 \in L^2(U_r).
\]
Testing \eqref{eq:outer_test} with $\Psi(u,v)$ as in \eqref{eq:jacobian_energy}
and applying \eqref{eq:winding} on the outer circle gives
\[
 0\le\int_{U_r}\psi(F)\rho|\nabla u|^2\dx[z]
 =\int_{\partial(r\D)}\Psi(u,v)\,\partial_\tau v\dx[s]
 =\operatorname{wind}(F|_{\partial(r\D)},0).
\]
If the winding number vanishes, the proof of Lemma~\ref{lem:winding}(a)
excludes zeros in $U_r$ since $U_r$ is connected.

If $F$ vanishes near infinity, testing \eqref{eq:outer_test} with
$u$ for large $r$ gives $\nabla u=0$ in $U_r$ and hence $F\equiv0$.
With this observation in place of Dirichlet uniqueness, the proof of
Lemma~\ref{lem:winding}(b) gives uniqueness in \eqref{eq:inf} and
absence of zeros for $c\ne0$.

\emph{Matching the traces.}
A holomorphic function $F$ on $\{|z|>1\}$ with
$F\in H^1(\{1<|z|<2\};\C)$ extends to a global solution if and only if
\begin{equation}\label{eq:ext}
 A\big((\Re F)|_{\partial\D}\big)=\partial_\theta\big((\Im F)|_{\partial\D}\big)
 \qquad\text{in }H^{-1/2}(\partial\D).
\end{equation}
Necessity follows from Lemma~\ref{lem:minimizer}. Conversely, let $u$
be the minimizer with trace $\Re F$. By the same lemma and
\eqref{eq:ext} we can fix the constant in its stream function $v$
uniquely by $v|_{\partial\D}=\Im F$. Gluing $u+iv$ to $F$ gives the
unique extension. By Lemma~\ref{lem:minimizer} the interior extension
is a continuous real-linear map from the closed subspace of
$H^{1/2}(\partial\D;\C)$ defined by \eqref{eq:ext} into
$H^1_{\rm loc}(U;\C)\cap H^1(C;\C)$.

\emph{The boundary equation.}
For mean-free $f\in H^{1/2}(\partial\D)$ set
\[
 F(z):=e^{kz+\bar k/z}\big(c-i\mathcal S f(z)\big)\qquad(|z|>1).
\]
Since $f$ has mean zero, $\mathcal S f$ vanishes at infinity by
Lemma~\ref{lem:extension}(a). Thus $F$ satisfies \eqref{eq:inf}.
Its trace on $\partial\D$ is
$q(\Re c+f)+iq(\Im c-\Re\mathcal S f)$ with $q(z):=e^{2\Re(kz)}$.
Thus \eqref{eq:ext} is equivalent to
\begin{equation}\label{eq:fred}
 A(qf)+\partial_\theta(q\Re\mathcal S f)
 =(\Im c)\partial_\theta q-(\Re c)Aq .
\end{equation}
Both sides of \eqref{eq:fred} annihilate constants since $A$ is symmetric,
$A1=0$ and tangential derivatives have mean zero.

\emph{Solvability.}
We show that the operator
\[
 f\mapsto\partial_\theta(q\Re\mathcal S f)-\Lambda_{\partial\D}^{\mathrm{DtN}}(1)(qf)
\]
is compact from $H^{1/2}(\partial\D)$ into its dual.
For $f,g\in H^{1/2}(\partial\D)$ let $v=v_1^f$ and let $-u$ be
its stream function as in Lemma~\ref{lem:extension}.
Since $J\nabla u=\nabla v$, \eqref{eq:tangent} and \eqref{eq:local_dtn} give
\[
 \begin{aligned}
 &\pair{\partial_\theta(q\Re\mathcal S f)-\Lambda_{\partial\D}^{\mathrm{DtN}}(1)(qf)}{g}_{\partial\D}\\
 &\quad=\int_\D\big(J\nabla(qu)-\nabla(qv)\big)\cdot\nabla v_1^g\dx[z]
 =\int_\D\big(uJ\nabla q-v\nabla q\big)\cdot\nabla v_1^g\dx[z].
 \end{aligned}
\]
Here we used $qv$ as a lift of $qf$. Compactness follows since
$f\mapsto(u,v)$ is compact into $L^2(\D;\R^2)$ and
$g\mapsto\nabla v_1^g$ is bounded into $L^2(\D;\R^2)$.

Thus the operator on the left of \eqref{eq:fred} is a compact
perturbation of $f\mapsto(A+\Lambda_{\partial\D}^{\mathrm{DtN}}(1))(qf)$.
The latter is an isomorphism from $\Hd^{1/2}(\partial\D)$ onto
$\Hd^{-1/2}(\partial\D)$. Indeed, $A\ge0$, $A1=0$ and
$\Lambda_{\partial\D}^{\mathrm{DtN}}(1)$ is coercive on mean-free
traces. Thus $qf$ is determined up to a constant. The zero mean
of $f$ fixes this constant since $\int_{\partial\D}q^{-1}\dx[s]>0$.

For $c=0$ uniqueness gives $F=0$ and hence $qf=\Re F|_{\partial\D}=0$.
Thus the operator in \eqref{eq:fred} is injective and the Fredholm
alternative gives existence.

\emph{Parameter dependence.}
The operator and right hand side in \eqref{eq:fred} depend
real-analytically on $(\Re k,\Im k)$ since $q$ does so in
$C^1(\overline\D)$. The Neumann series for the inverse gives the
same dependence for $f$, which is real-linear in $c$.
The exterior formula and the continuous linear extension give the
asserted dependence of $F_c$ in $H^1_{\rm loc}(U_\infty;\C)$
and, by \eqref{eq:local_bound}, locally uniformly in $z$.
Uniqueness gives $F_c(z,0)=c$.

By \eqref{eq:fred}, $A$ determines $f$ and hence $F_c$ for $|z|>1$.
The function $\zeta\mapsto e^{-k/\zeta}F_c(1/\zeta,k)$ extends
holomorphically to $\D$ with value $c$ at zero. Cauchy's formula
on $|\zeta|=1/2$ shows that \eqref{eq:inf} holds locally uniformly
in $k$ and may be differentiated in $\Re k$ and $\Im k$.
\end{proof}

\subsection{An equation in the complex parameter}\label{sec:parameter}

We write $k=s+it$ with $s,t\in\R$. The Cauchy--Riemann equations
for $k\mapsto e^{kz}$ and uniqueness in Lemma~\ref{lem:cgo} yield
the following equation in $k$.

\begin{lemma}[The parameter equation]\label{lem:parameter}
For every $k\in\C$ the exterior values of $F_1$ and $F_i$ determine
the coefficient
\begin{equation}\label{eq:outer_coeff}
 \lambda(k):=\lim_{|z|\to\infty}ze^{-kz}\big(F_1(z,k)+iF_i(z,k)\big).
\end{equation}
For $\ell=\Re$ or $\ell=\Im$ let
\[
 Y(z,k):=\ell(F_1(z,k))-i\ell(F_i(z,k)).
\]
Then $\ell(F_c)=\Re(cY)$ for all $c\in\C$. For each $z\in U_\infty$
the function $Y(z,\cdot)$ is real-analytic and satisfies
\begin{equation}\label{eq:rows}
 (\partial_s+i\partial_t)Y=\overline{\lambda Y},\qquad
 Y(z,0)=
 \begin{cases}1&\text{if }\ell=\Re,\\ -i&\text{if }\ell=\Im.\end{cases}
\end{equation}
For each choice of $\ell$ and every $(z,k)\in U_\infty\times\C$
there exists $c\in\C$ with $|c|=1$ such that
\begin{equation}\label{eq:row_value}
 \frac{Y(z,k)}{Y(z,0)}=\frac{F_c(z,k)}c\ne0 .
\end{equation}
\end{lemma}

\begin{proof}
The limit in \eqref{eq:outer_coeff} exists since
$e^{-kz}(F_1+iF_i)$ is holomorphic at infinity with value $1+i^2=0$.
By Cauchy's formula on $|z|=2$ and Lemma~\ref{lem:cgo},
$\lambda$ depends real-analytically on $k$.
Differentiating \eqref{eq:ext} in $s,t$ preserves the trace condition.
Thus $\partial_sF_c$ and $\partial_tF_c$ are global solutions by the
continuous real-linear extension in the proof of Lemma~\ref{lem:cgo}.
By the product rule,
\[
 e^{-kz}(\partial_s F_1+\partial_t F_i)
 =\partial_s(e^{-kz}F_1)+\partial_t(e^{-kz}F_i)
   +ze^{-kz}(F_1+iF_i)\longrightarrow\lambda(k)
\]
as $|z|\to\infty$, since the first two terms tend to zero.
Likewise $e^{-kz}(\partial_t F_1-\partial_s F_i)\to i\lambda(k)$.
Uniqueness therefore gives
\[
 \partial_s F_1+\partial_t F_i=F_{\lambda(k)},\qquad
 \partial_t F_1-\partial_s F_i=F_{i\lambda(k)} .
\]
Real linearity gives $\ell(F_c)=\Re(cY)$ and hence
$(\partial_s+i\partial_t)Y=\ell(F_{\lambda(k)})+i\ell(F_{i\lambda(k)})
=\overline{\lambda(k)Y}$.
The value at zero and real analyticity follow from Lemma~\ref{lem:cgo}.

Since $\ell(w)=\Re(wY(z,0))$ for every $w\in\C$, the real-linear map
$c\mapsto F_c(z,k)-cY(z,k)/Y(z,0)$ takes values in $\ker\ell$.
This space is one-dimensional, so the map vanishes at some $|c|=1$.
Lemma~\ref{lem:cgo} gives \eqref{eq:row_value}.
\end{proof}

To compare solutions of \eqref{eq:rows} we need their behavior for
large $|k|$. By \eqref{eq:row_value} it suffices to study $F_c/c$
uniformly in $|c|=1$.

\subsection{Energy and area of the logarithm}\label{sec:area}

For $|c|=1$ we define $L_c\colon U_\infty\times\C\to\C$ by
\[
 e^{L_c(z,k)}=F_c(z,k)/c,\qquad L_c(z,0)=0,
\]
choosing the logarithm jointly continuous in $(z,k)$. Indeed, the
homotopy $(z,k,\alpha)\mapsto F_c(z,\alpha k)/c$, $0\le\alpha\le1$,
starts at one and never vanishes, so its logarithm with initial value
zero exists and is continuous. For fixed $k,c\in\C$ with $|c|=1$,
local uniformity in \eqref{eq:inf} gives $r>1$ such that
\[
 \left|e^{-\alpha kz}F_c(z,\alpha k)/c-1\right|<\tfrac12
 \qquad\text{for all }|z|>r\text{ and }0\le\alpha\le1 .
\]
Thus $L_c(z,\alpha k)-\alpha kz$ agrees with the principal logarithm of
$e^{-\alpha kz}F_c(z,\alpha k)/c$ by continuity in $\alpha$. In particular,
$L_c(z,k)-kz\to0$ as $|z|\to\infty$.

\begin{lemma}[Energy and area of the logarithm]\label{lem:area}
For $k,c\in\C$ with $|c|=1$, let $L=L_c(\cdot,k)$.
For every $r>1$ we have
\begin{equation}\label{eq:area_bound}
 0\le\int_{U_r}\det DL\dx[z]\le\pi r^2|k|^2,\qquad
 U_r=U_\infty\cap r\D .
\end{equation}
For $k\ne0$ and $\psi\in C_c^\infty(\C)$ we also have
\begin{equation}\label{eq:area}
 \int_{U_\infty}\psi(L)\det DL\dx[z]=\int_\C\psi(\zeta)\dx[\zeta].
\end{equation}
\end{lemma}

\begin{proof}
Fix $r>1$. For $\psi\in C_c^\infty(\C)$ and for $\psi\equiv1$ define
$\Psi(a,b):=\int_0^a\psi(s+ib)\dx[s]$ for $a,b\in\R$ as in the proof
of Lemma~\ref{lem:winding}(a). We first show that
\begin{equation}\label{eq:log_stokes}
 \int_{U_r}\psi(L)\det DL\dx[z]
 =\int_{\partial(r\D)}\Psi(\Re L,\Im L)\,\partial_\tau\Im L\dx[s].
\end{equation}
Put $p(\zeta)=ce^\zeta$ and $u+iv=F_c(\cdot,k)=p(L)$.
As in \eqref{eq:log_jac}, $L\in H^1_{\rm loc}(U_\infty;\C)$ and
$\det DL=\rho|\nabla u|^2/|F_c|^2\ge0$ a.e.\ in $U_\infty$.

For $\psi\in C_c^\infty(\C)$ we construct $W\in C^\infty(\C)$ with
$\det D(W,\Im p)=\psi$. As in the proof of Lemma~\ref{lem:winding}(a),
we integrate along horizontal segments, now in the local coordinates
$a+ib:=p(\zeta)$. For $s$ between $0$ and $a$ with $s+ib\ne0$ we have
\[
 \Re\frac{s+ib}{a+ib}=\frac{sa+b^2}{a^2+b^2}>0 .
\]
Thus we can use the principal logarithm to define
\[
 \zeta_s:=\zeta+\log\frac{s+ib}{a+ib},\qquad
 W(\zeta):=\int_0^a\frac{\psi(\zeta_s)}{s^2+b^2}\dx[s],
\]
where the integrand is set to zero at $s+ib=0$.
Then $p(\zeta_s)=s+ib$ whenever $s+ib\ne0$, and $\zeta_a=\zeta$.
Since $\Re\zeta_s=\log|s+ib|$ and $\supp\psi$ is compact, the integrand
vanishes unless $d\le|s+ib|\le M$ for some $0<d<M$. In particular,
it vanishes near $s+ib=0$, so $W$ is of class $C^\infty$.

For fixed $s$ with $s+ib\ne0$, differentiating $p(\zeta_s)=s+ib$
in the coordinates $a,b$ gives
\[
 \partial_a\zeta_s=0,\qquad \partial_b\zeta_s=\frac{i}{s+ib}.
\]
Hence
\[
 \partial_a W=\frac{\psi(\zeta)}{|p(\zeta)|^2},\qquad
 \det D(W,\Im p)=|p'|^2\partial_a W=\psi .
\]
The same bounds on $|s+ib|$ show that $W$, $\partial_a W$ and
$\partial_b W$ are bounded. Since $\nabla v=\rho J\nabla u$, the
local chain rule gives, for some $C_\psi>0$,
\[
 \sqrt\rho\,|\nabla(W\circ L)|
 \le C_\psi(1+\rho)\sqrt\rho\,|\nabla u|\in L^2(U_r).
\]
Thus $W\circ L$ is admissible in \eqref{eq:outer_test} since it is
bounded and $\rho$ is bounded below by a positive constant on the
collar and the exterior annulus. We have
\[
 \psi(L)\det DL=\det D(W\circ L,v)=\rho\nabla u\cdot\nabla(W\circ L).
\]
Let $H\in C^\infty(\overline{r\D};\C)$ extend the $C^\infty$ trace
of $L$ on $\partial(r\D)$. By the chain rule,
\[
 \det D(W\circ H,\Im p(H))=\psi(H)\det DH
 =\det D(\Psi(\Re H,\Im H),\Im H).
\]
Thus \eqref{eq:outer_test} and two applications of \eqref{eq:tangent}
on $r\D$ give
\[
 \begin{aligned}
 \int_{U_r}\psi(L)\det DL\dx[z]
 &=\int_{\partial(r\D)}W(L)\,\partial_\tau v\dx[s]\\
 &=\int_{r\D}\psi(H)\det DH\dx[z]
 =\int_{\partial(r\D)}\Psi(\Re L,\Im L)\,\partial_\tau\Im L\dx[s].
 \end{aligned}
\]

Choose $0\le\psi_j\in C_c^\infty(\C)$ increasing to one with
$\psi_j=1$ on $j\D$. For $j>\max_{\partial(r\D)}|L|$ the corresponding
primitive satisfies $\Psi_j(\Re L,\Im L)=\Re L$ on $\partial(r\D)$.
Since $\det DL\ge0$, monotone convergence gives \eqref{eq:log_stokes}
for $\psi\equiv1$. Hence
\[
 \int_{U_r}\det DL\dx[z]
 =\int_{\partial(r\D)}\Re L\,\partial_\tau\Im L\dx[s]
 \le\pi r^2|k|^2 .
\]
The inequality follows as in \eqref{eq:log_energy} since $L(z)-kz$
is holomorphic for $|z|>1$ and vanishes at infinity.

Let $k\ne0$ and $\psi\in C_c^\infty(\C)$. Choose $\delta>0$ with
$\supp\psi\subset\delta\D$. Since $L(z)-kz\to0$ at infinity, there
exists $r>1$ such that
\[
 |L(z)-kz|+\delta<|kz|\qquad\text{for all }|z|\ge r.
\]
Thus $\psi(L)=0$ for $|z|\ge r$ and on $\partial(r\D)$ the straight
line homotopy from $L(z)$ to $kz$ stays outside $\delta\D$.
Hence $L$ winds once about zero on this circle. By
\eqref{eq:log_stokes} and \eqref{eq:winding},
\[
 \int_{U_\infty}\psi(L)\det DL\dx[z]
 =\int_{\partial(r\D)}\Psi(\Re L,\Im L)\,\partial_\tau\Im L\dx[s]
 =\int_\C\psi(\zeta)\dx[\zeta].\qedhere
\]
\end{proof}

\subsection{A common limit for large parameters}

Let $\rho_1,\rho_2$ satisfy \eqref{eq:weight_assumptions} on the same
domain $U$. For $j=1,2$ let $A_j$ be the operator in
\eqref{eq:weighted_energy} for $\rho_j$. A superscript $(j)$ indicates
the corresponding functions, in particular $F_c^{(j)}$ and $L_c^{(j)}$.
The bound \eqref{eq:area_bound} gives compactness as in
Lemma~\ref{lemma:estimate}. We use \eqref{eq:area} to prove that
every limit is injective.

\begin{lemma}[A common limit for large parameters]\label{lem:limits}
Suppose $F_1^{(1)}(z,k)=F_1^{(2)}(z,k)$ for all $|z|>1$ and $k\in\C$.
For every sequence $(k_n)$ in $\C$ with $r_n:=|k_n|\to\infty$
there exist a subsequence, again denoted by $(k_n)$, and an injective
holomorphic function $G\colon U_\infty\to\C$ such that for every
compact $K\subset U_\infty$,
\begin{equation}\label{eq:limits}
 \max_{j=1,2}\ \sup_{z\in K,\,|c|=1}
 \left|\frac{L_c^{(j)}(z,k_n)}{r_n}-G(z)\right|\longrightarrow0 .
\end{equation}
For $j=1,2$ and each fixed $c\in\C$ with $|c|=1$ the convergence
to $G$ along this subsequence is also weak in
$H^1_{\rm loc}(U_\infty;\C)$.
\end{lemma}

\begin{proof}
\emph{Energy bounds.}
There exists $C_*>0$ and for each compact $K\subset U_\infty$ there
exists $C_K>0$ such that for both conductivities and all $k,c\in\C$
with $|c|=1$,
\begin{equation}\label{eq:bounds}
 |L_c(z,k)|\le C_K|k|\quad(z\in K),\qquad
 |L_c(z,k)-kz|\le C_*|k|/|z|\quad(|z|\ge2).
\end{equation}
For $k=0$ we have $L_c(\cdot,0)=0$. For $k\ne0$ write $L=L_c(\cdot,k)$.
By Lemma~\ref{lem:basic} and the chain rule,
\[
 |DL|^2=(\rho+\rho^{-1})\det DL\qquad\text{a.e.\ in }U_\infty .
\]
Thus \eqref{eq:area_bound} bounds $DL/|k|$ in $L^2_{\rm loc}(U_\infty;\R^{2\times2})$
uniformly in $k\ne0$ and $|c|=1$ since $\rho,1/\rho\in L^\infty_{\rm loc}(U_\infty)$.
As in Lemma~\ref{lemma:estimate}, \eqref{eq:oscillation} gives
local equicontinuity of $L_c/|k|$. Applying \eqref{eq:oscillation}
along finite chains of overlapping disks in $U_\infty$ bounds its
oscillation on $K\cup\partial(2\D)$. Both $kz$ and $L(z)-kz$ have mean zero
on $\partial(2\D)$, which proves the first estimate. For the second,
apply the maximum principle to $z\mapsto z(L(z)-kz)$ for $|z|\ge2$.
Its singularity at infinity is removable since $L(z)-kz$ vanishes there.

\emph{Compactness and holomorphy.}
Fix one conductivity and let $|c_n|=1$. By Arzel\`a--Ascoli and weak
compactness we may pass to a diagonal subsequence with $r_n>0$,
$k_n/r_n\to p$, $|p|=1$, and $G_n:=L_{c_n}(\cdot,k_n)/r_n\to G$
locally uniformly and weakly in $H^1_{\rm loc}(U_\infty;\C)$.
On every disk $B\Subset U_\infty$ the solution
$F_{c_n}(\cdot,k_n)=c_n e^{r_nG_n}$ has no zeros and
$|DF_{c_n}(\cdot,k_n)|/(r_n|F_{c_n}(\cdot,k_n)|)=|DG_n|$ is bounded
in $L^2(B)$. Lemma~\ref{lem:log_derivatives} applied to $\rho|_B$ gives
\[
 \db G_n=\frac{\db F_{c_n}(\cdot,k_n)}{r_n F_{c_n}(\cdot,k_n)}
 \rightharpoonup0\qquad\text{in }L^2(B;\C).
\]
Thus $G$ is holomorphic by Weyl's lemma. By \eqref{eq:bounds},
$|G(z)-pz|\le C_*/|z|$ for $|z|\ge2$, so $G$ is nonconstant.

\emph{Injectivity of the limit.}
Let $0\le\psi\in C_c^\infty(\C)$. Applying \eqref{eq:area} to
$\zeta\mapsto r_n^{-2}\psi(\zeta/r_n)$ gives
\[
 \int_{U_\infty}\psi(G_n)\det DG_n\dx[z]=\int_\C\psi(\zeta)\dx[\zeta].
\]
Write $G_n=u_n+iv_n$ and define $\Psi$ from $\psi$ as in the proof of
Lemma~\ref{lem:winding}(a). Since
$\psi(G_n)\det DG_n=\det D(\Psi(u_n,v_n),v_n)$, integration by parts
gives for every $\chi\in C_c^\infty(U_\infty)$ with $0\le\chi\le1$
\[
 \int_{U_\infty}\chi\psi(G_n)\det DG_n\dx[z]
 =-\int_{U_\infty}\Psi(u_n,v_n)J\nabla\chi\cdot\nabla v_n\dx[z].
\]
The right hand side converges to the same expression for $G$ since
$\Psi(u_n,v_n)$ converges locally uniformly and $\nabla v_n$ weakly
in $L^2_{\rm loc}(U_\infty;\R^2)$. As $\det DG_n\ge0$ a.e.\ and
$\det DG=|G'|^2$, it follows that
\[
 \int_{U_\infty}\chi\psi(G)|G'|^2\dx[z]
 =\lim_{n\to\infty}\int_{U_\infty}\chi\psi(G_n)\det DG_n\dx[z]
 \le\int_\C\psi(\zeta)\dx[\zeta].
\]
By monotone convergence the inequality also holds for $\chi\equiv1$.

Suppose $G(z_1)=G(z_2)$ for distinct $z_1,z_2\in U_\infty$.
Since $G$ is nonconstant and holomorphic, we can choose disjoint
disks about $z_1,z_2$ in $U_\infty$ on which $G'$ has no zeros
except possibly at the centers. The images of the disks are open
and thus share a value distinct from $G(z_1)$. By the inverse
function theorem, $G$ maps two disjoint open sets biholomorphically
onto the same disk $B$ about this value. For a nonnegative
$\psi\in C_c^\infty(B)$ of integral one, a change of variables on
each set gives $2\le\int_{U_\infty}\psi(G)|G'|^2\dx[z]\le1$,
a contradiction.

\emph{Independence of $c$.}
For fixed $z,k$ the map $c\mapsto F_c(z,k)$ is a real-linear
isomorphism by Lemma~\ref{lem:cgo}. Hence $F_c/F_1$ is real if and
only if $c$ is real. Since $F_c/F_1=c$ at $k=0$, continuity in $k$
shows that $\Im(F_c/F_1)$ and $\Im c$ have the same sign.
Thus $F_c/(cF_1)\notin(-\infty,0]$ for $|c|=1$.
As $L_c=L_1=0$ at $k=0$, we obtain
\[
 L_c-L_1=\log\frac{F_c}{cF_1},\qquad
 |\Im(L_c-L_1)|<\pi .
\]

Choose the subsequence for $j=1$ and $c=1$. For $j=2$ and $c=1$
every further limit agrees with $G$ on $|z|>1$ by equality of the
exterior solutions along the segment from $0$ to $k_n$, hence on
$U_\infty$ by the identity theorem.

Now fix $j\in\{1,2\}$ and let $(c_n)$ be any sequence with $|c_n|=1$.
By the bound $|\Im(L_{c_n}^{(j)}-L_1^{(j)})|<\pi$, every subsequential
limit of $L_{c_n}^{(j)}(\cdot,k_n)/r_n$ has the same imaginary part
as $G$. Both functions are holomorphic, so they differ by a real
constant. By \eqref{eq:bounds} both differ from $pz$ by at most
$C_*/|z|$ for $|z|\ge2$. Hence the constant is zero. Since $(c_n)$
was arbitrary, compactness gives \eqref{eq:limits}. The local $H^1$
bounds and uniqueness of the limit give the asserted weak convergence.
\end{proof}

\paragraph{Remark.}
For $U=\D$ and $\rho=\sigma\in L^\infty_+(\D)$ the compactness
argument above also proves \cite[Theorem~7.2]{astala2006calderon}.
Indeed, $U_\infty=\C$, so Liouville's theorem gives $G(z)=pz$.
By the second bound in \eqref{eq:bounds}, every sequence with
$|k_n|\to\infty$ and $|c_n|=1$ thus has a subsequence along which
$(L_{c_n}(z,k_n)-k_nz)/|k_n|\to0$ uniformly on $\C$. Hence
\[
 \lim_{|k|\to\infty}\ \sup_{z\in\C,\,|c|=1}
 \left|\frac{L_c(z,k)}{k}-z\right|=0 .
\]
Let $\mu=(1-\sigma)/(1+\sigma)$, extended by zero outside $\D$.
For $k\ne0$ let
$\varphi_\lambda(\cdot,k)\in H^1_{\rm loc}(\C;\C)$ satisfy
(7.4) and (7.5) of \cite{astala2006calderon}, where
$\lambda\in\partial\D$ denotes the free parameter in (7.5).
Since $|\db\varphi_\lambda|\le\norm\mu_\infty|\partial\varphi_\lambda|$
with $\norm\mu_\infty<1$, the Jacobian determinant is positive a.e.\
on $\{D\varphi_\lambda\ne0\}$. Thus $\varphi_\lambda$ is continuous
by Lemma~\ref{lem:basic}(iv). Choose $c\in\C$ with $c^2=\bar\lambda$.
By the chain rule and $c\lambda=\bar c$, $c\exp(ik\varphi_\lambda)$
solves \eqref{eq:beltrami} and satisfies \eqref{eq:inf} with $ik$
in place of $k$. By Lemma~\ref{lem:winding}(b) it equals $F_c(\cdot,ik)$.
The normalization at infinity gives $L_c(z,ik)=ik\varphi_\lambda(z,k)$,
so $\varphi_\lambda(z,k)\to z$ uniformly in $z$ and $\lambda$
as $|k|\to\infty$.

\subsection{Determination of the interior values}\label{sec:interior}

We compare solutions of \eqref{eq:rows} in the parameter plane,
following \cite[Sections~5 and~8]{astala2006calderon}.

\begin{lemma}[Interior values of the global solutions]\label{lem:interior}
If $F_c^{(1)}(z,k)=F_c^{(2)}(z,k)$ for all $|z|>1$, all $k\in\C$
and both $c=1$ and $c=i$, then
\[
 F_c^{(1)}(z,k)=F_c^{(2)}(z,k)
 \qquad(z\in U_\infty,\ k,c\in\C).
\]
\end{lemma}

\begin{proof}
Fix $\ell=\Re$ or $\ell=\Im$ and let $Y$ be as in
Lemma~\ref{lem:parameter}. The coefficient $\lambda$ in \eqref{eq:rows}
is the same for both conductivities by \eqref{eq:outer_coeff}.

\emph{Logarithms.}
By \eqref{eq:row_value} and the proof of Lemma~\ref{lem:limits},
\begin{equation}\label{eq:delta}
 \delta(z,k):=L_1(z,k)+\log\frac{Y(z,k)}{Y(z,0)F_1(z,k)}
 \in\{L_c(z,k):|c|=1\}.
\end{equation}
This is the continuous logarithm of $Y(z,k)/Y(z,0)$ with
$\delta(z,0)=0$. The choice of $c$ in \eqref{eq:delta} may depend on
$j,\ell,z,k$. Since \eqref{eq:limits} holds uniformly in $|c|=1$,
$\delta^{(j)}(\cdot,k_n)/r_n$ converges locally uniformly to $G$
along the same subsequence for $j=1,2$ and both choices of $\ell$.

\emph{Separation of distinct points.}
Let $z,\zeta\in U_\infty$ with $z\ne\zeta$. We claim that
\begin{equation}\label{eq:separation}
 d(k):=\delta^{(1)}(z,k)-\delta^{(2)}(\zeta,k)\ne0
 \qquad(k\ne0).
\end{equation}
We first show that $d$ winds once about zero on $|k|=R$ for every
sufficiently large $R$ (Figure~\ref{fig:winding}, left).
By \eqref{eq:bounds} and \eqref{eq:delta} we can choose $z'$ of
sufficiently large modulus such that
\[
 |\delta^{(1)}(z',k)-\delta^{(2)}(\zeta,k)-kz'|<|kz'|
 \qquad\text{for all }k\ne0 .
\]
Hence $k\mapsto\delta^{(1)}(z',k)-\delta^{(2)}(\zeta,k)$ winds once
about zero on every circle $|k|=R>0$.
Join $z'$ to $z$ by a path with image $K\subset U_\infty\setminus\{\zeta\}$.
By Lemma~\ref{lem:limits},
\[
 \liminf_{|k|\to\infty}\ \min_{x\in K}
 \frac{|\delta^{(1)}(x,k)-\delta^{(2)}(\zeta,k)|}{|k|}>0 .
\]
Indeed, otherwise a subsequence of minimizing points converges to
some $x\in K$ with $G(x)=G(\zeta)$, contradicting injectivity.
Thus moving from $z'$ to $z$ along this path preserves the winding
number on all sufficiently large circles.

Since $Y^{(1)}(z,0)=Y^{(2)}(\zeta,0)$, $d$ is a continuous logarithm
of the nonvanishing real-analytic function $Y^{(1)}(z,\cdot)/Y^{(2)}(\zeta,\cdot)$.
Thus $d$ is real-analytic. Logarithmic differentiation and \eqref{eq:rows} give
\[
 |(\partial_s+i\partial_t)d|
 =|\lambda|\,|e^{-2i\Im d}-1|\le 2|\lambda|\,|d|.
\]
The winding number just computed excludes $d\equiv0$. At any zero of
$d$ let $m\ge1$ be the degree of its first nonzero homogeneous Taylor
term. Since $\lambda$ is locally bounded, the estimate shows that
the term of degree $m-1$ in $(\partial_s+i\partial_t)d$ vanishes.
Thus the leading term of $d$ satisfies the Cauchy--Riemann equations
and equals $\gamma h^m$ in the increment $h\in\C$, with $\gamma\ne0$.
The zero is therefore isolated and has local winding number $m$.
On a large circle the winding number is the sum of these local winding
numbers by additivity
on the disk with small disjoint disks about the zeros removed.
Since this sum is one and $d(0)=0$, there are no other zeros.
This proves \eqref{eq:separation}.

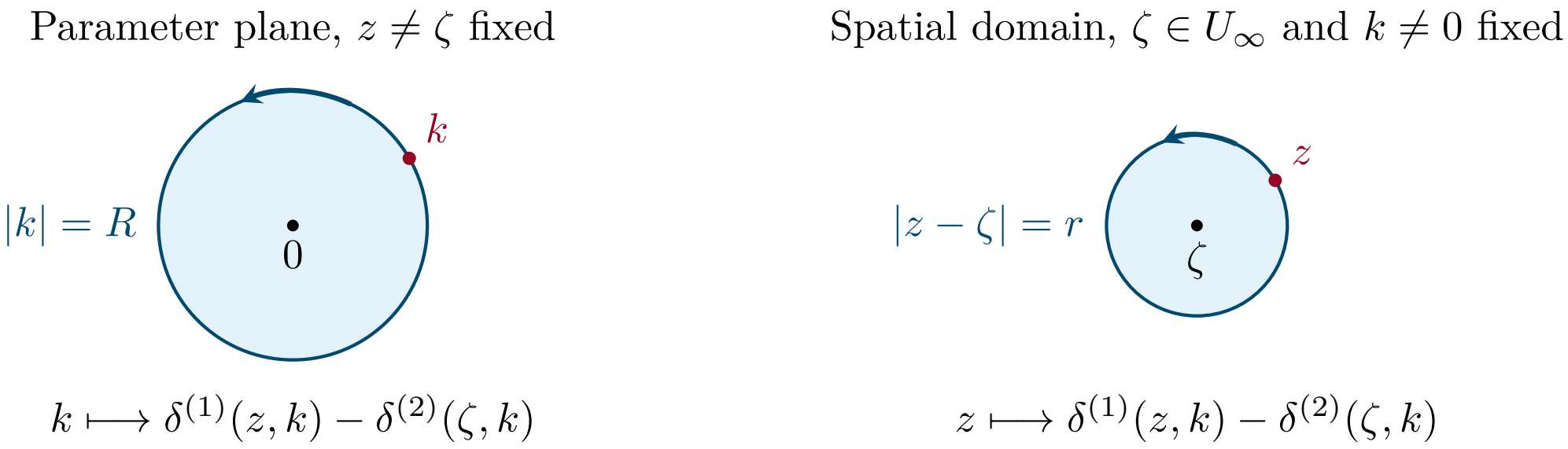
\begin{figure}[H]
\centering
\begin{tikzpicture}[font=\small,line cap=round,>=stealth]
\begin{scope}[xshift=-3.8cm]
\node at (0,1.65) {Parameter plane, $z\ne\zeta$ fixed};
\draw[GoetheBlue,thick,fill=GoetheLightBlue] (0,0) circle (1.13);
\draw[GoetheBlue,very thick,->] (65:1.13) arc(65:113:1.13);
\fill (0,0) circle (1.4pt) node[below] {$0$};
\fill[GoetheRed] (30:1.13) circle (1.6pt) node[above right] {$k$};
\node[GoetheBlue,anchor=east] at (-1.18,0) {$|k|=R$};
\node at (0,-1.62) {$k\longmapsto\delta^{(1)}(z,k)-\delta^{(2)}(\zeta,k)$};
\end{scope}
\begin{scope}[xshift=3.8cm]
\node at (0,1.65) {Spatial domain, $\zeta\in U_\infty$ and $k\ne0$ fixed};
\draw[GoetheBlue,thick,fill=GoetheLightBlue] (0,0) circle (.76);
\draw[GoetheBlue,very thick,->] (65:.76) arc(65:113:.76);
\fill (0,0) circle (1.4pt) node[below] {$\zeta$};
\fill[GoetheRed] (30:.76) circle (1.6pt) node[above right] {$z$};
\node[GoetheBlue,anchor=east] at (-.81,0) {$|z-\zeta|=r$};
\node at (0,-1.62) {$z\longmapsto\delta^{(1)}(z,k)-\delta^{(2)}(\zeta,k)$};
\end{scope}
\end{tikzpicture}
\caption{For sufficiently large $R$ and $\overline{B_r(\zeta)}\subset U_\infty$,
the indicated functions wind once about zero as the circles are traversed
counterclockwise.}
\label{fig:winding}
\end{figure}

\emph{Equality at each point.}
Fix $\zeta\in U_\infty$ and choose $r>0$ with
$\overline{B_r(\zeta)}\subset U_\infty$ (Figure~\ref{fig:winding}, right).
By \eqref{eq:separation}, the winding about zero of
\[
 z\longmapsto\delta^{(1)}(z,k)-\delta^{(2)}(\zeta,k)
\]
on $\partial B_r(\zeta)$ is independent of $k\ne0$, since $\C\setminus\{0\}$
is connected. Along a subsequence as in Lemma~\ref{lem:limits},
division by $|k_n|$ gives uniform convergence on the circle to
$G(z)-G(\zeta)$. This curve winds once about zero since $G$ is
holomorphic and injective. For every $k\ne0$ the difference thus
vanishes somewhere inside the circle. By \eqref{eq:separation}
this can only be at $z=\zeta$.
Consequently $Y^{(1)}=Y^{(2)}$ for both $\ell=\Re$ and $\ell=\Im$,
also at $k=0$. Since $\ell(F_c)=\Re(cY)$, this proves the assertion
for every $c\in\C$.
\end{proof}

\subsection{Proofs of Proposition~\ref{prop:outer} and Theorems~\ref{th:dir} and~\ref{th:neu}}\label{sec:final}

\begin{proof}[Proof of Proposition~\ref{prop:outer}]
By Lemma~\ref{lem:cgo}, $A_1=A_2$ gives equality of the exterior values.
By Lemma~\ref{lem:interior}, $F_1(\cdot,n)=u_n+iv_n$ is therefore
the same for both conductivities for every $n=1,2,\ldots$.
Since $\nabla v_n=\rho_1 J\nabla u_n=\rho_2 J\nabla u_n$,
we have $(\rho_1-\rho_2)DF_1(\cdot,n)=0$ a.e.\ in $U$.
By the chain rule the same holds for $DL_1(\cdot,n)$.
Since $\rho_1-\rho_2\in L^\infty(U)$, we obtain along the
subsequence in Lemma~\ref{lem:limits} for $k_n=n$
\[
 0=(\rho_1-\rho_2)\frac{DL_1(\cdot,n)}n
 \rightharpoonup(\rho_1-\rho_2)DG
 \qquad\text{in }L^2_{\rm loc}(U;\R^{2\times2}).
\]
Since $G$ is holomorphic and injective, $G'$ never vanishes.
Hence $\rho_1=\rho_2$ a.e.\ in $U$.
\end{proof}

\begin{proof}[Proof of Theorems~\ref{th:dir} and~\ref{th:neu}]
Use the same $\psi$ and $U$ for both conductivities. By Lemma~\ref{lem:attach},
the outer energies agree in \textup{(D)} if the local DtN maps agree
and in \textup{(N)} if the local NtD maps agree.
In either case Lemma~\ref{lem:weighted} gives $A_1=A_2$.
Proposition~\ref{prop:outer} yields $\rho_1=\rho_2$, so
Lemma~\ref{lem:weighted} gives $\widetilde\sigma_1=\widetilde\sigma_2$.
Pulling back by $\psi$ yields $\sigma_1=\sigma_2$ a.e.\ in $\Omega$.
\end{proof}

\paragraph{Use of generative AI.}
The author made extensive use of OpenAI Codex in developing the
mathematical arguments, writing the manuscript and checking the proofs.
Anthropic's Claude was used for additional proof checking and simplification.
The author acknowledges OpenAI and Anthropic for providing access to
\emph{ChatGPT for Academic Researchers} and the \emph{Claude Team plan
for scientists}, respectively.

\appendix
\section{A counterexample on a measurement set of positive length}\label{sec:cantor}

\begin{figure}[H]
\centering
\begin{tikzpicture}[font=\small,line cap=round]
\begin{scope}[xshift=-3.6cm]
\fill[GoetheBlue!9] (0,0) circle (1.24);
\draw[GoetheBlue,thick] (0,0) circle (1.24);
\draw[GoetheBlue!50,dashed] (-1.24,0)--(1.24,0);
\draw[GoetheRed,very thick] (-.62,0)--(-.42625,0) (-.34875,0)--(-.155,0)
                          (.155,0)--(.34875,0) (.42625,0)--(.62,0);
\node at (0,.64) {$\Omega$};
\draw[<->,GoetheBlue] (.84,-.48)--(.84,.48);
\node at (0,-1.62) {Reflection across $I$};
\end{scope}
\begin{scope}[xshift=1.8cm]
\foreach \j in {0,1,2,3} {
 \draw[GoetheRed,line width=2.1pt] (-2.4,1-.56*\j)--(2.4,1-.56*\j);
 \node[anchor=east] at (-2.57,1-.56*\j) {$\j$};
}
\foreach \j in {1,2,3}
 \draw[white,line width=3pt,line cap=butt] (-.6,1-.56*\j)--(.6,1-.56*\j);
\foreach \j in {2,3}
 \foreach \x in {-1.5,1.5}
  \draw[white,line width=3pt,line cap=butt] (\x-.15,1-.56*\j)--(\x+.15,1-.56*\j);
\foreach \x in {-2.025,-.975,.975,2.025}
 \draw[white,line width=3pt,line cap=butt] (\x-.0375,-.68)--(\x+.0375,-.68);
\node at (0,-1.62) {First stages of the construction};
\end{scope}
\end{tikzpicture}
\caption{Reflection across $I$ and the construction of the Cantor set $K$.
In the left panel, $K$ is represented by the four intervals of the second stage.}
\label{fig:cantor}
\end{figure}
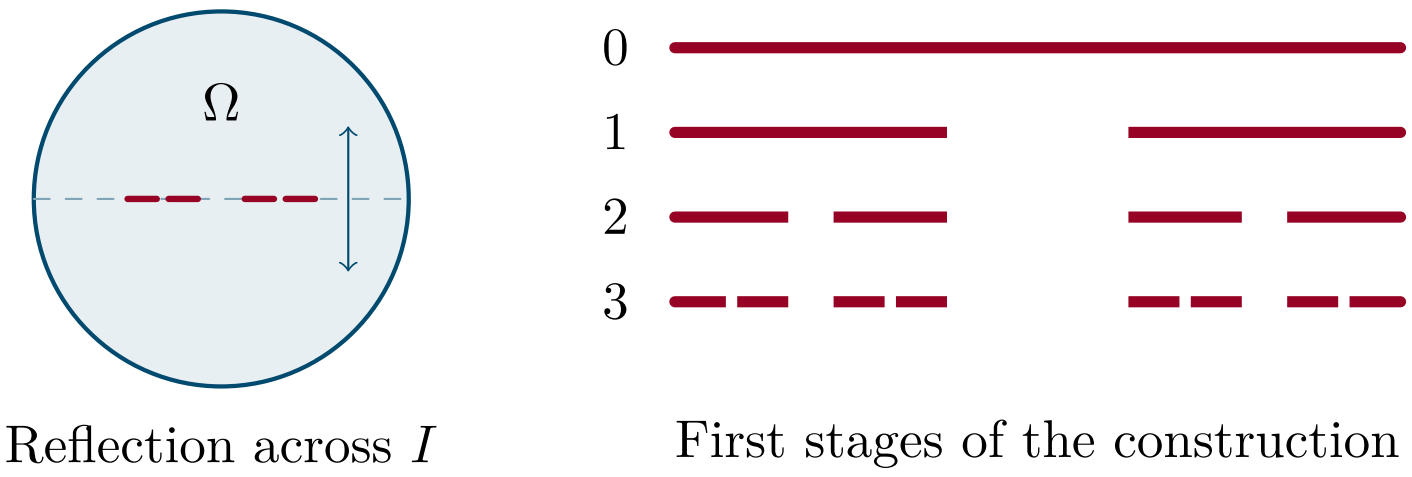

Identify $I=(-1,1)$ with the horizontal diameter of $\D$ via
$x\mapsto(x,0)$. Start with $[-1/2,1/2]\subset I$.
At stage $n\ge1$ remove an open middle interval of length $4^{-n}$
from each remaining interval (Figure~\ref{fig:cantor}).
Each step is possible since the intervals
at each stage have equal length and $\sum_{n\ge1}2^{n-1}4^{-n}=1/2$.
The resulting Cantor set $K$ has length $1/2$ and contains no nondegenerate
continuum since each interval at stage $n$ has length at most $2^{-n}$.
Set
\[
 \Omega=\D\setminus K,\qquad \Sigma=K,\qquad
 \sigma_1(x,y)=2+y,\qquad \sigma_2(x,y)=2-y .
\]
The gaps connect the two half-disks, so $\Omega$ is a domain, and
$\Sigma$ is relatively open in $\partial\Omega=K\cup\partial\D$.
The smooth conductivities $\sigma_1,\sigma_2\in L^\infty_+(\Omega)$
differ almost everywhere. We show that
\[
 \Lambda_\Sigma^{\mathrm{DtN}}(\sigma_1)=\Lambda_\Sigma^{\mathrm{DtN}}(\sigma_2),
 \qquad
 \Lambda_\Sigma^{\mathrm{NtD}}(\sigma_1)=\Lambda_\Sigma^{\mathrm{NtD}}(\sigma_2).
\]

\paragraph{Traces on the diameter.}
For a related Cantor set construction and a general removability
criterion, see Koskela \cite[Theorem~2.3 and the proof of Theorem~A
in the planar case]{koskela1999removable}.
We show directly that $H^1(\Omega)=H^1(\D)$ by restriction.
For $u\in H^1(\Omega)$ the difference $j\in H^{1/2}(I)$ of the two
half-disk traces vanishes a.e.\ on $I\setminus K$.
For $x\in K$ let $G_n(x)$ be the gap removed from the interval of
stage $n-1$ containing $x$. It has length $4^{-n}$ and
$|x-s|\le 2^{1-n}$ for $s\in G_n(x)$. Since these gaps are disjoint
for fixed $x$, we have for every $N\ge1$
\[
 \infty>\int_I\!\int_I\frac{|j(x)-j(s)|^2}{|x-s|^2}\dx[s]\dx
 \ge \int_K\sum_{n=1}^N\int_{G_n(x)}
       \frac{|j(x)|^2}{|x-s|^2}\dx[s]\dx
 \ge \frac N4\int_K |j(x)|^2\dx .
\]
Hence $j=0$ a.e., so the two restrictions glue to a function in
$H^1(\D)$ with the same norm. Thus Poincar\'e's inequality modulo
constants holds on $\Omega$ and \eqref{eq:Neumann} is solvable in
$H^1(\Omega)$ for every admissible current.

\paragraph{Invariance under reflection.}
Reflection $(Ru)(x,y):=u(x,-y)$ preserves $H^1_0(\Omega)$ and induces
an isometry of $H^{1/2}(\partial\Omega)$. If $u\in H^1(\Omega)$ vanishes near
$\partial\D$, then $u-Ru$ has zero trace on both half-disk boundaries.
Extending its two restrictions by zero gives $u-Ru\in H^1_0(\Omega)$.
Thus $R$ fixes $H^{1/2}_{00}(\Sigma)$ pointwise by density.
Choose $\chi\in C_c^\infty(\D)$ equal to one near $K$ with $R\chi=\chi$.
Applying the same argument to $\chi u$ for arbitrary $u\in H^1(\Omega)$
gives $\chi(u-Ru)\in H^1_0(\Omega)$. Since $(1-\chi)(u-Ru)$ vanishes
near $K$, we have $u-Ru\in V_K$. Hence all currents in
$\widetilde H^{-1/2}_\diamond(\Sigma)$ act identically on the traces of $u$ and $Ru$.

Since $\sigma_2(x,y)=\sigma_1(x,-y)$, a change of variables gives
\[
 \int_\Omega \sigma_2\nabla(Ru)\cdot\nabla(Rv)\dx\dx[y]
 =\int_\Omega \sigma_1\nabla u\cdot\nabla v\dx\dx[y]
 \qquad\text{for all }u,v\in H^1(\Omega).
\]
Thus $Rv_{\sigma_1}^f=v_{\sigma_2}^f$ for every $f\in H^{1/2}_{00}(\Sigma)$.
For every $g\in\widetilde H^{-1/2}_\diamond(\Sigma)$, $R$ takes any solution of
\eqref{eq:Neumann} for $\sigma_1$ to a solution for $\sigma_2$ with
the same current. In both cases the energy is preserved, so
polarization gives both identities.

\paragraph{Nontriviality of the measurements.}
Using the common trace on $I$, we define
\[
 \pair{g}{u|_{\partial\Omega}}:=\int_K x\,u(x,0)\dx
 \qquad\text{for all }u\in H^1(\Omega).
\]
By the trace theorem on $\D_+$ the integral depends continuously
on $u$ in $H^1(\Omega)$. It vanishes on $V_K$ by density and on
constants by symmetry. Thus Poincar\'e's inequality gives continuity
in the gradient norm and $g\in\widetilde H^{-1/2}_\diamond(K)$. Its pairing with the
local voltage given by $x\chi$ is $\int_K x^2\dx>0$. Hence $g\ne0$,
the voltage is nonconstant and both corresponding energies are positive.

\begingroup
\small
\raggedright
\AddToHookNext{cmd/thebibliography/after}{\setlength{\parskip}{0pt}\setlength{\itemsep}{2pt minus .5pt}}
\bibliographystyle{abbrv}
\bibliography{literatur}
\endgroup
\end{document}